\documentclass[hidelinks,onefignum,onetabnum]{siamart220329}

\usepackage{lipsum}
\usepackage{amsfonts}
\usepackage{graphicx}
\usepackage{epstopdf}
\usepackage{algorithmic}
\usepackage{amssymb}
\ifpdf
  \DeclareGraphicsExtensions{.eps,.pdf,.png,.jpg}
\else
  \DeclareGraphicsExtensions{.eps}
\fi

\newsiamremark{remark}{Remark}
\newsiamremark{hypothesis}{Hypothesis}
\newsiamremark{example}{Example}
\crefname{hypothesis}{Hypothesis}{Hypotheses}
\newsiamthm{claim}{Claim}
\newsiamremark{fact}{Fact}
\crefname{fact}{Fact}{Facts}

\numberwithin{figure}{section}
\numberwithin{table}{section}

\title{The Rayleigh--Ritz Method For Approximating Minimal Invariant Pairs of Nonlinear Eigenvalue
Problems%
\thanks{\textbf{Funding:} This work was supported in part by the National Science Foundation of China under grant 12571404.}}

\author{ZHONGXIAO JIA\thanks{Corresponding author. Department of Mathematical Sciences, Tsinghua University, 100084 Beijing, China (jiazx@tsinghua.edu.cn).}
\and MENGYING LIU\thanks{Department of Mathematical Sciences, Tsinghua University, 100084 Beijing, China (lmy23@mails.tsinghua.edu.cn)}
}
\usepackage{amsopn}

\ifpdf
\hypersetup{
  pdftitle={THE RAYLEIGH--RITZ METHOD FOR APPROXIMATING A DESIRED MINIMAL INVARIANT PAIR OF NONLINEAR EIGENVALUE PROBLEMS},
 pdfauthor={ZHONGXIAO JIA AND MENGYING LIU}
}
\fi

\begin{document}

\maketitle

\begin{abstract}
This paper proposes a general framework of the Rayleigh--Ritz method for approximating a desired minimal
invariant pair $(X,L)$ of a regular nonlinear eigenvalue problem (NEP), which nontrivially extends
the method for computing individual eigenpairs of the NEP to the invariant pair and allows
the order of $L$ to be bigger than the dimension of the NEP and the columns of $X$ to be linearly dependent.
For a given proper projection subspace, the
method computes an approximate minimal invariant pair $(\tilde{X},N)$, called the Ritz pair, to
approximate $(X,L)$. Under the natural hypotheses that the deviations $\epsilon$
of $\operatorname{span}\{X\}$ from the projection subspaces tend to zero and that the projected NEPs are regular,
a general convergence theory is established for the Rayleigh--Ritz method: (i) the Ritz values,
i.e., the eigenvalues of $N$, converge to the eigenvalues of $L$ unconditionally; (ii) under a certain
uniform positiveness condition, $(\tilde{X},N)$ converges to $(X,L)$, and its minimality
index must equal that of $(X,L)$ as $\epsilon\to 0$; (iii) a compact bound for the residual norm of
$(\tilde{X},N)$ is established in terms of $\epsilon$; (iv)
accurate error estimates are derived for the Ritz values.
Numerical examples illustrate the theoretical results and analysis.
\end{abstract}



\section{Introduction}
\label{sec:introduction}
Consider the NEP
\begin{equation}\label{eq:NEP}
    T(\lambda)x=0,
\end{equation}
where $T(\cdot):\Omega\subseteq\mathbb{C}\to\mathbb{C}^{n \times n} $ is a nonlinear
holomorphic matrix-valued function in $\lambda\in \Omega$ with $\Omega$ a connected
open set. To avoid degenerate situations, we assume that $T(\cdot)$ is regular,
that is, $T(\lambda)$ does not have identically zero determinant for
all $\lambda\in\Omega$. The spectrum of $T(\cdot)$ in $\Omega$ is defined by the
set \cite{GuettelTisseur2017,MeerbergenMengiMichielsVanBeeumen2017}:
\begin{equation}
    \Lambda(T):=\{\lambda\in\Omega:\ \det (T(\lambda))=0\}.
\end{equation}
For any pair $(x,\lambda) \in \mathbb{C}^n \times \Lambda(T) $ with $x \neq 0$ satisfying \cref{eq:NEP},
we call $\lambda$ an eigenvalue and $x$ a corresponding right eigenvector. Similarly, a nonzero vector $y$ is
called a left eigenvector associated with $\lambda$ if it satisfies $y^H T(\lambda)=0$. Without confusion, a
right eigenvector is simply referred to as an eigenvector in this paper.
The spectrum $\Lambda(T)$ consists of isolated eigenvalues \cite{GuettelTisseur2017,MennickenMoller2003}, that
is, there exists an open neighborhood around each eigenvalue $\lambda\in\Lambda(T)$ such that no other
eigenvalues lie in this neighborhood. For more details on NEPs, we refer to
\cite{GuettelTisseur2017,MehrmannVoss2004}.

NEPs arise in a lot of applications, such as stability analysis of delay differential equations \cite{GuKharitonovChen2003,MichielsNiculescu2007}, dynamic analysis of damped structural systems \cite{KimBennighof2007}, and vibrational simulation of fluid-solid structures \cite{Voss2003}. For more applications of NEPs, see \cite{NLEVP2013,GuettelTisseur2017,MehrmannVoss2004} and the references therein.

The above $T(\lambda)$ can be represented as
\begin{equation}\label{eq:T_split}
    T(\lambda)=f_1(\lambda)T_1+f_2(\lambda)T_2+\cdots+f_k(\lambda)T_k,
\end{equation}
for some $k\leq n^2$, where $f_1,\ldots,f_k:\Omega\to\mathbb{C}$ are holomorphic functions,
$T_1,\ldots,T_k\in\mathbb{C}^{n\times n}$ are constant matrices. In many cases, $T(\cdot)$ is naturally
given in this form and $k\ll n^2$; for example, a polynomial eigenvalue problem of degree $d$ has such a
representation with $k=d+1$, where the functions $f_i$ can be monomials or polynomials of degree
not exceeding $d$, such as some Lagrange basis polynomials.

Several numerical methods have been developed to solve small to medium-sized NEPs. For example,
Newton-type methods \cite{AnseloneRall1968,Kressner2009,Lancaster1966,Li1992,Neumaier1985,Schreiber2008}
are popular choices. In the Hermitian setting, a class of Rayleigh quotient-type iterations,
called safeguarded iteration \cite{Werner1971}, is presented to compute the real eigenvalues of a
Hermitian NEP. We refer to \cite{GuettelTisseur2017} for a systematic account of numerical methods.
In this paper, we are concerned with the Rayleigh--Ritz method that is
commonly used to compute partial eigenvalues and eigenvectors of NEP \eqref{eq:NEP}.
There have been several concrete Rayleigh--Ritz methods,
such as the nonlinear Arnoldi method \cite{Voss2004}
and nonlinear Jacobi--Davidson-type methods \cite{BetckeVoss2004,Effenberger2013,Voss2007}, etc.
The Rayleigh--Ritz method projects the NEP onto a projection subspace $\mathcal{W}$ and then computes the Ritz
values and Ritz vectors, some of which are selected to approximate the desired eigenpairs
\cite{JiaZheng2025,LiaoBaiLeeKo2010}. An alternative is the refined Rayleigh--Ritz method proposed in
\cite{JiaZheng2025}, and it computes more accurate refined Ritz vectors to approximate the desired
eigenvectors, whose convergence, unlike the ordinary Ritz vectors, can be guaranteed under the hypotheses
that the projected NEPs are regular and the deviations of the desired eigenvectors from $\mathcal{W}$ tend
to zero.

If prescribed convergence criteria are not satisfied, $\mathcal{W}$ can be expanded, for instance, by one
step of Newton iteration \cite{GuettelTisseur2017} or updated properly with the dimension fixed.
Similar to numerical methods for small to medium-sized NEPs, for the Rayleigh--Ritz method and the refined
Rayleigh--Ritz method, once approximations to the current target eigenpairs have been obtained, certain
deflation or restarting techniques, in principle, may be employed to prevent repeated convergence
to the same eigenvalues \cite{BetckeMartaVoss2017,Effenberger2013,GuoLinWang1995,HuangLinMehrmann2016,Jarlebring2019,LiaoBaiLeeKo2010,Meerbergen2001,Voss2004}. This issue deserves further considerations but is beyond the scope of this paper.
Jia and Zheng \cite{JiaZheng2025} establish a general convergence theory of the Rayleigh--Ritz method for
computing individual eigenvalues and eigenvectors, and prove that the Ritz values converge unconditionally
but the Ritz vectors may converge erratically or even fail to converge when the subspace is sufficiently
accurate and the sequence of projected NEPs is regular.
The numerical examples in \cite{JiaZheng2025} justify the theoretical results and
analysis. However, the results and analysis in it are restricted to the case where the
concerning eigenvalues are simple and thus the associated eigenvectors are uniquely determined in essence.

We note that, theoretically speaking,
the regularity of projected NEPs cannot always be guaranteed and, even
for the linear generalized
eigenvalue problem of $(A-\lambda B)x=0$ of the regular matrix pair $\{A,B\}$, the directly
projected matrix pair may be singular.
Shao \cite{shao2026} has recently proposed a variant of the Rayleigh--Ritz method using randomization
so as to ensure the regularity in a probabilistic sense.
The method is an oblique projection
method, where the left (trial) subspace is generated randomly.
Fortunately, the regularity of projected NEPs and
projected linear generalized eigenvalue problems is rarely unsatisfied in practice.

For the linear eigenvalue problem, it is well known that
if several eigenvalues and associated eigenvectors are of interest then it is often general and more numerically stable to compute the eigenvalues and corresponding
invariant subspace (eigenspace) using
the Rayleigh--Ritz method \cite{JiaStewart2001,Stewart2001}. Kressner
\cite{Kressner2009} extends the concept of an invariant subspace of the linear eigenvalue problem to the NEP, and introduces invariant pairs, which enable us to represent a
group of eigenvalues and the corresponding
eigenvectors and generalized eigenvectors in a numerically robust way. To exclude invariant pairs containing redundant information,
Kressner \cite{Kressner2009} further introduces the concept of a minimal invariant pair.

In this paper, we set up a general framework of the Rayleigh--Ritz method for
computing a minimal invariant pair of the NEP \eqref{eq:NEP}. Notice that
for the linear eigenvalue problem it is straightforward to
extend the Rayleigh--Ritz method for computing individual eigenvalues and eigenvectors
to a group of eigenvalues and the
corresponding invariant subspace \cite{JiaStewart2001,Stewart2001},
which includes generalized eigenvectors whenever a desired eigenvalue is not semi-simple.
However, unlike the linear eigenvalue problem,
the situation changes fundamentally for NEPs, and a reasonable
extension of the Rayleigh--Ritz method to the computation of
minimal invariant pairs and its convergence analysis
face numerous serious difficulties. A crucial cause is that
the eigenvectors and, if any, generalized eigenvectors
corresponding to the desired eigenvalues of NEPs may be linearly dependent and the number
of desired eigenvalues may well be bigger than the scale $n$ of $T(\cdot)$. As a consequence, the choice
of projection subspace and the extension of the Rayleigh--Ritz method are highly
nontrivial and far more difficult than those for the linear eigenvalue problem, and
its convergence analysis is far more difficult and complicated than
that of the Rayleigh--Ritz method for computing
individual eigenvalues and eigenvectors of the NEP as done in \cite{JiaZheng2025}.

We first propose a general framework of the Rayleigh--Ritz method for approximating
a minimal invariant pair $(X,L)$ of the NEP. Then we establish
convergence results on the selected approximate minimal invariant pairs
$(\tilde{X},N)$, called the Ritz pairs. Specifically,
suppose that the projected NEPs are regular.
We prove that, as the deviations $\epsilon$ of the subspace $\operatorname{span}\{X\}$ from the
sequence of subspaces $\mathcal{W}$ tend to zero, the Ritz values, i.e., the eigenvalues of $N$, converge
unconditionally and, under a certain uniform positiveness condition,
the Ritz pairs $(\tilde{X},N)$ are ensured to converge to $(X,L)$ and their minimality indices
ultimately must equal that of the latter. In
the meantime, we establish a compact bound for the residual norm of
$(\tilde{X},N)$ in terms of $\epsilon$ and
accurate error estimates for the Ritz values. We make a detailed analysis on the uniform
positiveness condition and present numerical justifications.
Some of these results nontrivially extend the main
convergence results on the Rayleigh--Ritz method for the linear eigenvalue problem and for computing
simple eigenpairs of the NEP.
We present a number of numerical examples to confirm the theoretical results and analysis.
It is worth noting that, for a given general approximate invariant pair to $(X,L)$,
Szyld and Xue \cite{SzyldXue2014} establish an approximation bound in terms of its residual norm.
Ours is different and establishes an a-priori bound for
the residual norm of $(\tilde X,N)$ in terms of $\epsilon$.

The remainder of this paper is organized as follows. In \cref{sec:2}, we review the definition of
invariant pairs and minimal invariant pairs of NEPs as well as several basic properties. In
\cref{sec:3}, we
propose the Rayleigh--Ritz method for the computation of the minimal invariant pair,
and elaborate the
tools required for the subsequent convergence analysis. \Cref{sec:4} establishes
the unconditional convergence of Ritz
values. \Cref{sec:5} proves the convergence of Ritz pairs under the uniform positiveness condition,
and gives accurate
estimates of the Ritz values; we make a detailed analysis on the uniform positiveness condition,
proving that it fails to be met whenever there is at least one other Ritz value, i.e.,
one other eigenvalue of the projected NEP, arbitrarily close
to an eigenvalue of $N$; we present numerical examples to verify such a phenomenon.
In \cref{sec:6}, we establish a compact bound for the residual norms of the Ritz pairs in terms of $\epsilon$.
Numerical experiments are reported in \cref{sec:7} to
illustrate our theoretical results and analysis. Finally, we summarize the paper in \cref{sec:8}.

Throughout the paper, $\|\cdot\|$ denotes the Euclidean norm of a vector and the spectral norm of a
matrix, the superscript $H$ denotes the conjugate transpose, $\Lambda(\cdot)$
denotes the spectrum of a matrix, $I_m$ denotes the identity matrix of order $m$, and
$\sigma_{\min}(\cdot)$ and $\sigma_{\max}(\cdot)$ denote the
smallest and largest singular values of a matrix, respectively.

\section{Preliminaries}\label{sec:2}

\begin{definition}\label{def:invp}
    A pair $(X,L)\in \mathbb{C}^{n\times m}\times \mathbb{C}^{m\times m}$ is called an invariant pair of $T(\cdot)$ if $\mathcal{T}(X, L)=0$, where
    \begin{equation}\label{eq:invp1}
        \mathcal{T}(X, L):=\frac{1}{2\pi i}\int_\Gamma T(z)X(z I-L)^{-1} dz \in\mathbb{C}^{n\times m},
    \end{equation}
    and $\Gamma$ is a contour in $\Omega$ enclosing the eigenvalues of $L$ in its interior.
\end{definition}

From \cref{eq:T_split}, an invariant pair $(X,L)$ of $T(\cdot)$ satisfies
\begin{equation}\label{eq:invp2}
    \mathcal{T}(X,L)=T_1Xf_1(L)+T_2Xf_2(L)+\cdots+T_kXf_k(L)=0.
\end{equation}
\cref{def:invp} generalizes the concept of invariant subspaces of the linear eigenvalue problem
to NEPs. However, an invariant pair may contain redundant information.
To exclude invariant pairs containing redundant information, Kressner \cite{Kressner2009}
introduces the following definition of a minimal invariant pair; see also \cite{GuettelTisseur2017}.

\begin{definition}\label{def:minimal}
    A pair $(X, L)\in\mathbb{C}^{n\times m}\times\mathbb{C}^{m\times m}$ is called minimal if there is a positive integer $l$ such that
    \begin{displaymath}
        \operatorname{rank}(\mathcal{V}_{l}(X, L))=m,
    \end{displaymath}
    where
    \begin{equation}\label{eq:V_l}
        \mathcal{V}_{l}(X, L)=\begin{bmatrix}
            X\\XL\\\vdots\\XL^{l-1}
        \end{bmatrix}.
    \end{equation}
    The smallest such $l$ is called the minimality index of the pair $(X,L)$.
\end{definition}

For a minimal invariant pair $(X,L)\in\mathbb{C}^{n\times m}\times \mathbb{C}^{m\times m}$ with the minimality index $l_*$, Kressner
\cite{Kressner2009} proves that $l_*\leq m$. Moreover, Beyn \cite{Beyn2012} proves that
$\operatorname{rank}(\mathcal{V}_{l}(X,L))=m$ whenever $l$ is no smaller
than the sum of the largest partial
multiplicities of the eigenvalues of $L$. In other words, $l_*$ is no larger than the sum of the largest
partial multiplicities of the eigenvalues of $L$; see \cite{GuettelTisseur2017} for
the definition of partial multiplicities of an eigenvalue. Furthermore, G\"{u}ttel and Tisseur
\cite{GuettelTisseur2017} note that the minimality index of an invariant pair is generally equal to one when
$m\leq n$. Besides, as shown in \cite[Theorem 3]{BetckeKressner2009}, if an invariant pair $(X,L)$ is
non-minimal, then there exists a minimal invariant pair $(\hat{X}, \hat{L})\in\mathbb{C}^{n\times
\hat{m}}\times \mathbb{C}^{\hat{m}\times \hat{m}}$ with the minimality index
$l_*$, where $\hat{m}<m$, such that ${\rm rank}(\mathcal{V}_{l_*}(\hat{X}, \hat{L}))=\hat{m}$,
$\operatorname{span}\{\hat{X}\}$ =
$\operatorname{span}\{X\}$, and $\operatorname{span}\{\mathcal{V}_{l_*}(\hat{X}, \hat{L})\}$ =
$\operatorname{span}\{\mathcal{V}_{l_*}(X,L)\}$. That is, any invariant pair can be turned
into a minimal invariant pair. We point out
that the paper \cite{BetckeKressner2009} concerns the polynomial eigenvalue
problem, but Theorem 3 in it holds for NEPs since its proof does not make use of any unique property of
polynomials.

It is easy to verify the following results, which will be frequently used in the sequel.

\begin{lemma}[\cite{Kressner2009}]\label{lem:kre}
Let $(X, L)\in \mathbb{C}^{n\times m}\times \mathbb{C}^{m\times m}$ be a minimal invariant pair of $T(\cdot)$. Then
\begin{enumerate}
    \item\label{item1} for any invertible matrix $S\in \mathbb{C}^{m\times m}$, $(XS,S^{-1}LS)$ is also a minimal invariant pair of $T(\cdot)$;
    \item\label{item2} the eigenvalues of $L$ are the (partial) eigenvalues of $T(\cdot)$.
\end{enumerate}
\end{lemma}

\cref{lem:kre} indicates that
if $(u,\lambda)$ is an eigenpair of $L$ then $(Xu,\lambda)$ is an eigenpair of $T(\cdot)$. That is, the
eigenvalues of $L$ are eigenvalues of $T(\cdot)$ and $\operatorname{span}\{X\}$ contains the
associated eigenvectors. However, the relationship between the multiplicities of $\lambda$ as an
eigenvalue of $L$ and of $T(\cdot)$ is not specified. To characterize invariant pairs that fully capture
the eigenstructure of $T(\cdot)$, the following definition gives the concept of a simple invariant
pair, also referred to as a complete invariant pair \cite{GuettelTisseur2017,Kressner2009}.

\begin{definition}\label{def:simple}
    An invariant pair $(X,L)\in\mathbb{C}^{n\times m}\times\mathbb{C}^{m\times m}$ of $T(\cdot)$ is called
    simple if $(X,L)$ is minimal and the algebraic multiplicity of each eigenvalue of $L$ is identical to
    the algebraic multiplicity of it as an eigenvalue of $T(\cdot)$.
\end{definition}

\section{The Rayleigh--Ritz method}\label{sec:3}

Suppose that we want to find a minimal invariant pair $(X,L)\in\mathbb{C}^{n\times
m}\times\mathbb{C}^{m\times m}$ of $T(\cdot)$ with the minimality index $l_*$ and $(X,L)$ is normalized so
that the columns of $\mathcal{V}_{l_*}(X,L)$ are orthonormal and thus $\|X\|\leq 1$.
Write $\mathcal{X}:=\operatorname{span}\{X\}$.
Given a sequence of $\bar{m}$-dimensional subspaces $\mathcal{W}\subseteq\mathbb{C}^n$, where $\bar{m}\geq
\operatorname{rank}(X)$, a general projection method projects NEP \cref{eq:NEP} onto each $\mathcal{W}$ to
obtain a small projected NEP, which is solved to deliver an approximation to the desired $(X,L)$. The
(orthogonal) Rayleigh--Ritz method with the same left (test) and right (search) projection subspaces
$\mathcal{W}$ forms a large class of projection methods and computes partial
eigenvalues and eigenvectors of $T(\cdot)$.

Instead of computing individual eigenvalues $\lambda$ and the corresponding eigenvectors $x$ using
the Rayleigh--Ritz method, we attempt to extend the method to the computation of $(X,L)$.
\cref{alg:RR} describes the general framework of this kind of Rayleigh--Ritz method.
Notice that we do not require $\bar m \geq m$; rather we only require that $\bar m$ satisfy
${\rm rank}(X)\leq \bar m<n$. This
is extremely important for a projection method that solves the NEP because, unlike the
linear eigenvalue problem,
it is distinctive that we may well have $m>n$, the dimension
of $T(\cdot)$, but ${\rm rank}(X)\leq n$
always. Furthermore, to ensure that the method is well defined,
we naturally assume that the projected $B(\cdot)$ is regular
throughout the paper.
Therefore, given the regular NEP \eqref{eq:NEP}, how to ensure
the regularity of a projected NEP via some equivalence transformations
is very significant and deserves considerations.
Without additional conditions, it is worth noting that the minimality index
$\tilde{l}$ of $(Z,N)$ and equivalently $(\tilde X,N)$ in \cref{alg:RR} does not necessarily equal the minimality
index $l_*$ of $(X,L)$; when $\tilde{l}=l_*$ occurs is one of our main concerns and
will be analyzed in detail later.

\begin{algorithm}
\caption{The Rayleigh--Ritz method for computing the minimal invariant pair $(X,L)$.}\label{alg:RR}
\begin{algorithmic}[1]
\STATE Compute an orthonormal basis $W$ of $\mathcal{W}$.
\STATE Form $B(\lambda)=W^H T(\lambda)W\in \mathbb{C}^{\bar{m}\times \bar{m}}$.
\STATE Compute a minimal invariant pair $(Z,N)\in\mathbb{C}^{\bar{m}\times m}\times\mathbb{C}^{m\times m}$
of $B(\cdot)$ with $\Lambda(N)\simeq\Lambda(L)$ such that the columns of $\mathcal{V}_{\tilde{l}}(Z,N)$
are orthonormal, where $\tilde{l}$ is the minimality index of $(Z,N)$.
\STATE Take $(\tilde{X},N)=(WZ,N)$ to approximate the desired minimal invariant pair $(X,L)$ of $T(\cdot)$.
\end{algorithmic}
\end{algorithm}

We point out that the SS--RR method \cite{GuettelTisseur2017,YokotaSakurai2013} constructs
$\mathcal{W}$ in a specific manner when the eigenvectors and generalized eigenvectors
corresponding to the eigenvalues on $\Omega$ are linearly dependent but the method does not
explicitly compute $(X,L)$.

Since $T(\cdot)$ is holomorphic on $\Omega$, the projected $B(\cdot)$ defined in \cref{alg:RR} is so too on $\Omega$. Consequently,
\begin{equation}\label{eq:B_ZN}
    \mathcal{B}(Z, N):=\frac{1}{2\pi i}\int_\Gamma B(z)Z(zI-N)^{-1} dz
\end{equation}
is well defined for a given contour $\Gamma$ in $\Omega$ enclosing the spectrum $\Lambda(N)$ in its interior. Moreover, by \cref{def:invp}, $\mathcal{B}(Z,N)=0$ whenever $(Z,N)$ is an invariant pair of $B(\cdot)$. By \cref{eq:invp2} and the definition of $B(\cdot)$, we have
\begin{equation}\label{eq:B_ZN_split}
    \mathcal{B}(Z,N)=W^HT_1WZf_1(N)+\cdots+W^HT_kWZf_k(N).
\end{equation}

The following theorem indicates that, provided that $\mathcal{X}\subseteq \mathcal{W}$ exactly, \cref{alg:RR} can find the desired minimal invariant pair $(X,L)$.

\begin{theorem}\label{thm:RR}
    With the notation above, if $\mathcal{X}\subseteq\mathcal{W}$, then there exists a minimal invariant
    pair $(Y,L)\in\mathbb{C}^{\bar{m}\times m}\times\mathbb{C}^{m\times m}$ of $B(\cdot)$ with the
    minimality index $l_*$ such that $(\tilde X,L)=(WY,L)=(X,L)$ is the desired
    minimal invariant pair of $T(\cdot)$.
\end{theorem}

\begin{proof}
Since $\mathcal{X}\subseteq\mathcal{W}$, there exists a matrix $Y\in\mathbb{C}^{\bar{m}\times m}$ such that $X = WY$. Then, from \cref{eq:B_ZN_split} we obtain
    \begin{equation}\label{eq:B_YL}
        \begin{aligned}
        \mathcal{B}(Y,L)&=W^H(T_1WYf_1(L)+T_2WYf_2(L)+\cdots+T_kWYf_k(L))\\
        &=W^H\mathcal{T}(X,L)=0.
        \end{aligned}
    \end{equation}
    Thus, $(Y,L)$ is an invariant pair of $B(\cdot)$. Since $(X,L)$ is the desired
    minimal invariant pair of
    $T(\cdot)$ with the minimality index $l_*$ and $W$ is column orthonormal,
    $(Y,L)$ is the minimal invariant pair of $B(\cdot)$ with the minimality index $l_*$.
\end{proof}

In computations, however, it is exceptionally rare that $\mathcal X\subseteq\mathcal W$. Rather, one
manages to construct $\mathcal W$ such that it contains as much information as possible on $\mathcal{X}$.
From now on, write $\mathcal{W}_{\epsilon}:=\mathcal{W}$ and the orthonormal $W_{\epsilon}:=W$ with
$\epsilon$ denoting the deviation of the desired $\mathcal{X}$ from the subspace $\mathcal{W}$, defined by
\begin{equation}\label{eq:epsilon}
    \epsilon=\sin \angle{(\mathcal{X},\mathcal{W}_{\epsilon})}=\|(I-P_{\mathcal{W}_{\epsilon}})P_\mathcal{X}\|=\|W_{\epsilon,\perp}^HQ_x\|,
\end{equation}
the sine of the largest canonical angle of $\mathcal{X}$ and $\mathcal{W}_\epsilon$, where
$P_{\mathcal{W}_{\epsilon}}$ and $P_{\mathcal{X}}$ are the orthogonal projectors onto $\mathcal{W}_{\epsilon}$
and $\mathcal{X}$, respectively, the columns of $W_{\epsilon,\perp}$ form an orthonormal basis of the
orthogonal complement of $\mathcal{W}_{\epsilon}$ with respect to $\mathbb{C}^n$ and the columns of $Q_x$ form
an orthonormal basis of $\mathcal{X}$. As is particularly addressed in \cite{JiaStewart2001}, if ${\rm
dim}(\mathcal{W}_{\epsilon})>{\rm dim}(\mathcal{X})$, then $\sin \angle{(\mathcal{X},\mathcal{W}_{\epsilon})}$
is not symmetric in its arguments: $\sin \angle{(\mathcal{W}_{\epsilon},\mathcal{X})}\equiv1$, but $\sin
\angle{(\mathcal{X},\mathcal{W}_{\epsilon})}<1$ provided $\mathcal{X}$ is not deficient in
$\mathcal{W}_{\epsilon}$;
$\sin\angle(\mathcal{X},\mathcal{W}_\epsilon)\equiv\sin\angle(\mathcal{W}_\epsilon,\mathcal{X})$ only
when  ${\rm dim}(\mathcal{X})={\rm dim}(\mathcal{W}_\epsilon)$.

It is known from \cref{eq:epsilon} that there exists $x\in\mathcal{X}$ such that $\sin \angle{(x,v)}\geq
\epsilon$ for any $v\in\mathcal{W}_{\epsilon}$. Thus, a projection method definitely cannot find an accurate
approximation to $x$ and also cannot find an accurate approximation to
the desired minimal invariant pair $(X,L)$ if $\epsilon$ is not sufficiently small. Therefore, $\epsilon\to 0$
is a necessary condition for the convergence of any projection method, under which
we examine the convergence of \cref{alg:RR}.

In the sequel, the representation of $X$ in the coordinate system specified by $W_{\epsilon}$ will play a key
role. We now clarify this representation. Let $\operatorname{rank}(X)=r$. Then $X$ has the following
rank-revealing QR decomposition
\begin{equation}\label{eq:X_QR}
    X\Pi=Q_xR_x
\end{equation}
where $\Pi\in\mathbb{C}^{m\times m}$ is a permutation matrix, the columns of
$Q_x\in\mathbb{C}^{n\times r}$ are orthonormal,
and the upper triangular matrix $R_x\in\mathbb{C}^{r\times m}$ has nonzero diagonals whose absolute values
decrease. Express $Q_x$ and $X$ as the orthogonal sums:
\begin{align}
    Q_x&=W_{\epsilon}Y_{Q_x}+W_{\epsilon,\perp} Y_{Q_x,\perp},\label{eq:Qx_decomp}\\
    X&=W_{\epsilon}Y+W_{\epsilon,\perp} Y_\perp.\label{eq:X_decomp}
\end{align}
Therefore, from \cref{eq:X_QR,eq:Qx_decomp,eq:X_decomp} we obtain
\begin{equation}\label{eq:Y and Y_perp}
    Y=Y_{Q_x}R_x\Pi^H, Y_\perp=Y_{Q_x,\perp}R_x\Pi^H.
\end{equation}
By \cref{eq:Qx_decomp} and the definition of $\epsilon$ in \cref{eq:epsilon}, we have
\begin{equation}\label{eq:norm_Y_perp}
    \|Y_{Q_x,\perp}\|=\|W_{\epsilon,\perp}^HQ_x\|=\epsilon.
\end{equation}

\section{Convergence of the Ritz values}\label{sec:4}
The following result shows that the pair $(Y,L)$ is an exact minimal invariant pair of
some perturbed $B(\cdot)+E(\cdot)$ with $B(\cdot)$
defined in \cref{alg:RR}, which is a nontrivial generalization of \cite[Theorem 2.1]{JiaZheng2025}.

\begin{theorem}\label{thm:perturbation}
    For a given $\bar m$-dimensional subspace $\mathcal{W}_\epsilon$, assume that $B(\lambda)=W_\epsilon^HT(\lambda)W_\epsilon$ is regular, and let $\epsilon$ and $Y$ be defined in \cref{eq:epsilon} and \cref{eq:Y and Y_perp}, respectively. If $\epsilon<1$, there exists a matrix-valued function $E(\lambda):\lambda\in\Omega\subseteq\mathbb{C}\to\mathbb{C}^{\bar m\times\bar m}$ satisfying
    \begin{equation}\label{eq:norm_E(z)}
        \|E(\lambda)\|\leq\frac{\epsilon}{\sqrt{1-\epsilon^2}}\|T(\lambda)\|
    \end{equation}
    such that $(Y,L)$ is a minimal invariant pair of $B(\cdot)+E(\cdot)$ with the minimality index $l_*$.
\end{theorem}

\begin{proof}
    From \cref{eq:invp2} and $\begin{pmatrix}
            W_\epsilon&W_{\epsilon,\perp}
        \end{pmatrix}\begin{pmatrix}
            W_\epsilon^H\\W_{\epsilon,\perp}^H
        \end{pmatrix}=I_n$, we obtain
    \begin{equation}\label{eq:expansion}
        W_\epsilon^H\left [T_1\begin{pmatrix}
            W_\epsilon&W_{\epsilon,\perp}
        \end{pmatrix}\begin{pmatrix}
            W_\epsilon^H\\W_{\epsilon,\perp}^H
        \end{pmatrix}Xf_1(L)+\cdots+T_k\begin{pmatrix}
            W_\epsilon&W_{\epsilon,\perp}
        \end{pmatrix}\begin{pmatrix}
            W_\epsilon^H\\W_{\epsilon,\perp}^H
        \end{pmatrix}Xf_k(L)\right ]=0.
    \end{equation}
    By \cref{eq:X_decomp} and \cref{eq:Y and Y_perp}, we have
    $$
    W_\epsilon^HX=Y \mbox{\ \ and\ \ } W_{\epsilon,\perp}^HX=Y_{Q_x,\perp}R_x\Pi^H.
    $$
    Substituting them into \cref{eq:expansion} and making use of \cref{eq:B_YL} give
    \begin{equation}\label{eq:B+mix}
        \mathcal{B}(Y,L)+W_\epsilon^HT_1W_{\epsilon,\perp} Y_{Q_x,\perp}R_x\Pi^Hf_1(L)+\cdots+W_\epsilon^HT_kW_{\epsilon,\perp} Y_{Q_x,\perp}R_x\Pi^Hf_k(L)=0.
    \end{equation}
    It follows from \cref{eq:Qx_decomp,eq:norm_Y_perp} that 
   \begin{equation}\label{eq:sigma_YQx}
       \sigma_{\min}(Y_{Q_x})=\sqrt{1-\epsilon^2}.
    \end{equation}
    Since $\epsilon<1$, $Y_{Q_x}\in\mathbb{C}^{\bar{m}\times r}$ is of full column rank. We orthonormalize the columns of $Y_{Q_x}$ by setting
    \begin{equation}\label{eq:hat_Y}
        \hat{Y}_{Q_x}=Y_{Q_x}P\quad \text{with }P=(Y_{Q_x}^HY_{Q_x})^{-\frac{1}{2}}.
    \end{equation}
    Construct the matrix-valued function
    \begin{equation}\label{eq:Ez}
        E(\lambda)=W_\epsilon^HT_1W_{\epsilon,\perp} Y_{Q_x,\perp}P\hat{Y}_{Q_x}^Hf_1(\lambda)+\cdots+W_\epsilon^HT_kW_{\epsilon,\perp} Y_{Q_x,\perp}P\hat{Y}_{Q_x}^Hf_k(\lambda),
    \end{equation}
    and define
    \begin{equation}\label{eq:mathcal(E)}
        \mathcal{E}(Y, L)=\frac{1}{2\pi i}\int_\Gamma E(z)Y(zI-L)^{-1} dz,
    \end{equation}
    where $\Gamma$ in $\Omega$ is a contour enclosing the spectrum $\Lambda(L)$ in its interior. Since $E(\cdot)$ is holomorphic in $\Omega$, the integral $\mathcal{E}(Y,L)$ is well defined. By \cref{eq:invp2} and the definition of $E(\cdot)$ in \cref{eq:Ez}, we obtain
    \begin{equation*}
        \mathcal{E}(Y,L)=W_\epsilon^HT_1W_{\epsilon,\perp} Y_{Q_x,\perp}P\hat{Y}_{Q_x}^H Y f_1(L)+\cdots+W_\epsilon^HT_kW_{\epsilon,\perp} Y_{Q_x,\perp}P\hat{Y}_{Q_x}^H Y f_k(L).
    \end{equation*}
    It follows from \cref{eq:Y and Y_perp,eq:hat_Y} that $Y=\hat{Y}_{Q_x}P^{-1}R_x\Pi^H$. Substituting
    it into the above relation yields
    \begin{equation*}
        \begin{aligned}
            \mathcal{E}(Y,L)=&W_\epsilon^HT_1W_{\epsilon,\perp} Y_{Q_x,\perp}P\hat{Y}_{Q_x}^H(\hat{Y}_{Q_x}P^{-1}R_x\Pi^H)f_1(L)+\cdots\\
            &+W_\epsilon^HT_kW_{\epsilon,\perp} Y_{Q_x,\perp}P\hat{Y}_{Q_x}^H(\hat{Y}_{Q_x}P^{-1}R_x\Pi^H)f_k(L),\\
        \end{aligned}
    \end{equation*}
    which, by $\hat{Y}_{Q_x}^H\hat{Y}_{Q_x}=I_r$ with $r={\rm rank}(X)$,
     is exactly the second term in \cref{eq:B+mix}. Hence
    \begin{equation}\label{eq:B+E}
        \mathcal{B}(Y,L)+\mathcal{E}(Y,L)=0,
    \end{equation}
    showing that $(Y,L)$ is an invariant pair of $B(\cdot)+E(\cdot)$.

    That the minimality index
    of $(Y,L)$ is $l_*$ has been
    proved in \cref{thm:RR}. It remains to estimate the perturbation $E(\lambda)$ in \cref{eq:Ez}. From
    \cref{eq:T_split} and \cref{eq:Ez}, we have
    \begin{equation*}
        \|E(\lambda)\|=\|W_\epsilon^HT(\lambda)W_{\epsilon,\perp} Y_{Q_x,\perp}P\hat{Y}_{Q_x}^H\|.
    \end{equation*}
Since
    \begin{equation*}
        \|Y_{Q_x,\perp}\|=\epsilon,\quad\|P\|=\|(Y_{Q_x}^HY_{Q_x})^{-1/2}\|
        =\sigma_{\min}(Y_{Q_x})^{-1}=\frac{1}{\sqrt{1-\epsilon^2}},
    \end{equation*}
we obtain
    \begin{equation*}
        \|E(\lambda)\|\leq\frac{\epsilon}{\sqrt{1-\epsilon^2}}\|T(\lambda)\|,
    \end{equation*}
    which completes the proof.
\end{proof}

Based on \cref{thm:perturbation}, we can establish the unconditional convergence of Ritz values. To this end, we first present the following result.

\begin{lemma}\label{lem:sigma_ritzvalue}
Let the eigenvalues of $L$ be $\lambda_i$, $i=1,...,m$. Then the smallest singular value $\sigma_{\min}(B(\lambda_i))$ satisfies
\begin{equation}\label{eq:sigma_ritzvalue}
    \sigma_{\min}(B(\lambda_i))\leq\frac{\epsilon}{\sqrt{1-\epsilon^2}}\|T(\lambda_i)\|,\quad i=1,...,m
\end{equation}
\end{lemma}
\begin{proof}
    For the matrix $L$, there exists a unitary matrix $S\in\mathbb{C}^{m\times m}$ such that $S^{H}LS$ is upper triangular. From item 1 of \cref{lem:kre}, $(YS,S^{H}LS)$ is also a minimal invariant pair of $B(\cdot)+E(\cdot)$. Hence, without loss of generality, we assume that $L$ is upper triangular. For any eigenvalue $\lambda_i$ of $L$, we can reorder the diagonal entries of $L$ so that a specific $\lambda_i$ appears in the $(1,1)$-position. It follows from \cref{eq:B+E} that
    \begin{equation*}\label{eq:B+E_y}
        (\mathcal{B}(Y,L)+\mathcal{E}(Y,L))e_1=(B(\lambda_i)+E(\lambda_i))y=0,
    \end{equation*}
    where $e_1$ is the first canonical basis vector and $y$ denotes the first column of $Y$. According to
    \cref{def:minimal} and the subsequent paragraph, since $(Y,L)$ is minimal, we have $y\neq 0$. Then by
    \cref{eq:norm_E(z)}, we obtain
    \begin{equation*}
        \sigma_{\min}(B(\lambda_i))=\underset{\|v\|=1}{\min}\|B(\lambda_i)v\|\leq\frac{\|B(\lambda_i)y\|}{\|y\|}=\frac{\|E(\lambda_i)y\|}{\|y\|}\leq\frac{\epsilon}{\sqrt{1-\epsilon^2}}\|T(\lambda_i)\|.
    \end{equation*}
    Thus, \cref{eq:sigma_ritzvalue} holds for each eigenvalue $\lambda_i$ of $L$.
\end{proof}

\cref{lem:sigma_ritzvalue} shows that the matrix $B(\lambda_i)$ becomes nearly singular
as $\epsilon\to 0$. This enables us to establish the following convergence result for the concerning
eigenvalues of  $N$, i.e., the selected Ritz values, indicating that the $m$ Ritz values
converge to the eigenvalues of $L$ unconditionally.

\begin{theorem}\label{thm:ritzvalue_con}
    For $N$ defined in \cref{alg:RR}, denote  by $\mu_i$, $i=1,\ldots,m$
    the eigenvalues of N. For each $\lambda_i\in\Lambda(L)$, there exists an index $j_i\in\{1,\ldots,m\}$
    such that $\mu_{j_i}\to\lambda_i$ as $\epsilon\to0$.
\end{theorem}

\begin{proof}
    By construction, each Ritz value $\mu_i$ satisfies $\sigma_{\min}(B(\mu_i))=0$.
    \cref{lem:sigma_ritzvalue} shows that $\sigma_{\min}(B(\lambda_i))\to0$ as $\epsilon\to0$ for each
    eigenvalue $\lambda_i\in\Lambda(L)$. Notice that $\Omega$ is open and the sequence of $B(\cdot)$ is regular.
    Since $\sigma_{\min}(B(\lambda))$
    is continuous in $\lambda\in\Omega$ and the eigenvalues of $L$ are isolated by the regularity of
    $T(\cdot)$, for sufficiently small $\epsilon$, the eigenvalues $\mu_i, i=1,\ldots,m$ must lie in
    $\Omega$. Moreover, for each $\lambda_i\in\Lambda(L)$ it follows that there exists an index
    $j_i\in\{1,\ldots,m\}$ such that $\mu_{j_i}\to\lambda_i$ as $\epsilon\to0$.
\end{proof}

Regarding the convergence
rates of the Ritz values to the desired $m$ eigenvalues, Jia and Zheng \cite{JiaZheng2025} establish the
following a priori estimates in terms of $\epsilon$, where $B(\cdot)$ is required to have finitely many
eigenvalues in $\Omega$ and their total number counting multiplicities does not exceed $\bar{m}$,
the dimension of $B(\cdot)$. In the current context, Theorem 2.10 in \cite{JiaZheng2025}
can be described as follows.

\begin{theorem}\label{thm:order of conv}
Suppose that $B(\cdot)\in\mathbb{C}^{\bar{m}\times \bar{m}}$ has finitely many eigenvalues $\mu_i$, $i=1,\ldots,s$, in $\Omega$ with partial multiplicities $m_{i,1}\geq m_{i,2}\geq\cdots\geq m_{i,d_i}$, and assume that $\sum_{i=1}^{s}\sum_{j=1}^{d_i}m_{i,j}\leq\bar{m}$ and that the eigenvectors and
generalized eigenvectors of $B(\cdot)$ corresponding to $\mu_1,\ldots,\mu_s$ are linearly independent. For $\mu_{j_i}$ converging to a simple $\lambda_i\in \Lambda(L)$, write $m_i:=m_{j_i,1}$. Then
\begin{equation}\label{eq:order of conv}
    |\mu_{j_i}-\lambda_i|=O(\varepsilon^{1/m_i}).
\end{equation}
\end{theorem}

Notice that $m_i$ is the size of the largest Jordan block of the Jordan matrix associated with the
eigenvalue $\mu_{j_i}$ in the Keldysh theorem \cite{GuettelTisseur2017}, and
it depends on $\epsilon$ and may change as $\epsilon$ changes. It is more likely that $m_i=1$
in practice when $\lambda_i$ is simple,
so that the Ritz values typically converge linearly.

\section{Convergence of the Ritz pairs}\label{sec:5}
Having proved the unconditional convergence of the eigenvalues of $N$, we now turn to the convergence of
the approximate minimal invariant pair $(\tilde{X},N)$ with the minimality index $\tilde{l}$, where
$\tilde{X}=W_\epsilon Z$ and $(Z,N)\in\mathbb{C}^{\bar{m}\times m}\times\mathbb{C}^{m\times m}$ is the
minimal invariant pair of $B(\cdot)$. For
brevity, we assume that the columns of $\mathcal{V}_{\tilde{l}}(Z,N)$ are
column orthonormal.

Before presenting a quantitative convergence analysis and showing if and how
$(\tilde{X},N)\rightarrow (X,L)$, $\tilde{l}\rightarrow l_*$ and $\mathcal{V}_{\tilde{l}}(\tilde{X},N)\rightarrow \mathcal{V}_{l_*}(X,L)$
as $\epsilon\rightarrow 0$,
we need some necessary preliminaries.

Define
\begin{equation}\label{eq:G}
    G=\begin{bmatrix}
        G_0\\G_1\\\vdots\\G_{\tilde{l}-1}
    \end{bmatrix}\in\mathbb{C}^{\tilde{l}\bar{m}\times m}\ \text{such that}\ G^H\mathcal{V}_{\tilde{l}}(Z,N)=I_m,
\end{equation}
which is introduced in \cite{Kressner2009} to fix the scaling ambiguity of $Z$ for a given invariant pair $(Z,N)$ of a NEP. 
In our context, with the above notation,
the minimal invariant pair $(Z,N)$ of $B(\cdot)$ is a root of the matrix operators
\begin{equation}
    \begin{aligned}
        &\mathcal{B}:(Z,N)\to B_1Zf_1(N)+\cdots+B_kZf_k(N),\\
        &\mathcal{G}:(Z,N)\to G^H\mathcal{V}_{\tilde{l}}(Z,N)-I_m,
    \end{aligned}\label{eq:BG_operator}
\end{equation}
where $B_i=W_\epsilon^HT_iW_\epsilon$, $i=1,\ldots,k$. Note that $G$ is considered constant and not treated as a function of $Z$ and $N$ \cite{Kressner2009}. The Fr\'echet derivatives of $\mathcal{B}$ and $\mathcal{G}$ at $(Z,N)$ are
\begin{equation}
    \begin{aligned}
        &\mathbb{D}\mathcal{B}_{(Z,N)}:(\Delta Z,\Delta N)\to \mathcal{B}(\Delta Z,N)+\sum_{i=1}^k B_iZ\mathbb{D}f_{i(N)}(\Delta N),\\
        &\mathbb{D}\mathcal{G}_{(Z,N)}:(\Delta Z,\Delta N)\to G_0^H\Delta Z+\sum_{i=1}^{\tilde{l}-1}G_i^H(\Delta ZN^i+Z\mathbb{D}N^i(\Delta N)).
    \end{aligned}\label{eq:BG_Frechet}
\end{equation}
Here $\mathbb{D}f_{i(N)}(\Delta N)$ and $\mathbb{D}N^i(\Delta N)$ are the Fr\'echet derivatives of $f_i(N)$ and $N^i$ at $N$ in the direction $\Delta N$, respectively.

The following result from \cite{Kressner2009} shows that the simple invariant pair $(Z,N)$ is a simple
root of the nonlinear matrix equation $(\mathcal{B}(Z,N),\mathcal{G}(Z,N))=(0,0)$.

\begin{lemma}\label{lem:L}
    Let $(Z,N)\in\mathbb{C}^{\bar{m}\times m}\times\mathbb{C}^{m\times m}$ be a minimal invariant pair of $B(\cdot)$. Then $(Z,N)$ is simple if and only if the Jacobian
    \begin{equation}\label{eq:L}
        \mathbb{L}_{(Z,N)}:(\Delta Z,\Delta N)\to(\mathbb{D}\mathcal{B}_{(Z,N)}(\Delta Z,\Delta N),\mathbb{D}\mathcal{G}_{(Z,N)}(\Delta Z,\Delta N))
    \end{equation}
   of the matrix operators \cref{eq:BG_operator} at $(Z,N)$ is invertible,
   where $\mathbb{D}\mathcal{B}_{(Z,N)}$ and $\mathbb{D}\mathcal{G}_{(Z,N)}$ are defined in \cref{eq:BG_Frechet}.
\end{lemma}

Let $E(\lambda)$ be defined in \cref{eq:Ez} and $(Y,L)$ be a minimal invariant pair of $B(\cdot)+E(\cdot)$. We write $E(\lambda)$  as
\begin{equation}\label{eq:E_i}
    E(\lambda)=\sum_{i=1}^k E_i f_i(\lambda),\ \text{where}\ E_i=W_\epsilon^HT_iW_{\epsilon,\perp} Y_{Q_x,\perp}P\hat{Y}_{Q_x}^H
\end{equation}
and $B_i=W_\epsilon^HT_iW_\epsilon$. Consider the following matrix operators
associated with the perturbed problem $\tilde{B}(\lambda)=B(\lambda)+E(\lambda)$:
\begin{equation}
    \begin{aligned}
        &\tilde{\mathcal{B}}:(Z,N)\to \sum_{i=1}^k (B_i+E_i)Zf_i(N)=:\mathcal{B}(Z,N)+\mathcal{E}(Z,N),\\
        &\mathcal{G}:(Z,N)\to G^H\mathcal{V}_{\tilde{l}}(Z,N)-I_m.
    \end{aligned}\label{eq:tildeBG_operator}
\end{equation}
Then the Jacobian of the matrix operators \cref{eq:tildeBG_operator} at
$(Z,N)$ is
\begin{equation}\label{eq:tildeL}
    \tilde{\mathbb{L}}_{(Z,N)}:(\Delta Z,\Delta N)\to(\mathbb{D}\tilde{\mathcal{B}}_{(Z,N)}(\Delta Z,\Delta N),\mathbb{D}\mathcal{G}_{(Z,N)}(\Delta Z,\Delta N)),
\end{equation}
where
\begin{equation*}\label{eq:tildeB_derivative}
    \mathbb{D}\tilde{\mathcal{B}}_{(Z,N)}:(\Delta Z,\Delta N)\to \mathbb{D}{\mathcal{B}}_{(Z,N)}(\Delta Z,\Delta N)+\mathcal{E}(\Delta Z,N)+\sum_{i=1}^k E_iZ\mathbb{D}f_{i(N)}(\Delta N).
\end{equation*}

We now specify the norms used for the invariant pair $(Z,N)$, the Fr\'echet derivative $\mathbb{D}\mathcal{B}_{(Z,N)}$ in \cref{eq:BG_Frechet} and the linear operator $\mathbb{L}_{(Z,N)}$ in
\cref{eq:L}, which are defined by
\begin{equation}\label{eq:norm_operator}
    \begin{aligned}
        &\|(Z,N)\|:=\left\|\begin{bmatrix}
        Z\\N
        \end{bmatrix}\right\|,\\
        &\|\mathbb{D}\mathcal{B}_{(Z,N)}\|:=\underset{\|(\Delta Z,\Delta N)\|\neq 0}{\max}\frac{\|\mathbb{D}\mathcal{B}(\Delta Z,\Delta N)\|}{\|(\Delta Z,\Delta N)\|},\\
        &\|\mathbb{L}_{(Z,N)}\|:=\underset{\|(\Delta Z,\Delta N)\|\neq 0}{\max}\frac{\|(\mathbb{D}\mathcal{B}(\Delta Z,\Delta N),\mathbb{D}\mathcal{G}(\Delta Z,\Delta N))\|}{\|(\Delta Z,\Delta N)\|}.
    \end{aligned}
\end{equation}
The norms of $\mathbb{D}\mathcal{G}$, $\mathbb{D}\tilde{\mathcal{B}}$ and $\tilde{\mathbb{L}}_{(Z,N)}$ are defined analogously. It is immediate that $\|Z\|\leq\|(Z,N)\|$ and $\|N\|\leq\|(Z,N)\|$. From the definitions of the norms given above, we have the following bound (cf. (4.14) of \cite{SzyldXue2014}):
\begin{equation}\label{eq:tildeL-L}
        \|\tilde{\mathbb{L}}_{(Z,N)}-\mathbb{L}_{(Z,N)}\|\leq\sum_{i=1}^{k} \|E_i\|(\|f_i(N)\|+\|Z\|\|\mathbb{D}f_{i(N)}\|).
\end{equation}
With the notation above, we state the following lemma, which is an adaptation of Theorem 4.9 of \cite{SzyldXue2014} with minor modifications to the assumptions there. It shows that, under appropriate conditions, the perturbed $B(\cdot)+E(\cdot)$ has an invariant pair close to $(Z,N)$.

\begin{lemma}\label{lem:ritzpairs_perturb}
    Let $(Z,N)$ be a simple invariant pair of $B(\cdot)$ that satisfies $\mathcal G(Z,N)=0$, and let $\mathcal
    U_Z$ and $\mathcal U_N$ be open neighborhoods of $Z$ and $N$, respectively. For the perturbed
    $\tilde{B}(\lambda)=B(\lambda)+E(\lambda)$, suppose that $\tilde{\mathbb{L}}_{(Z,N)}$ defined in
    \cref{eq:tildeL} is invertible at $(Z,N)$ and $\kappa=\|\tilde{\mathbb{L}}_{(Z,N)}^{-1}\|$, and
    there exists $\gamma>0$ such that
    $\|\tilde{\mathbb{L}}_{(Z_1,N_1)}-\tilde{\mathbb{L}}_{(Z_2,N_2)}\|\leq\gamma\|(Z_1,N_1)-(Z_2,N_2)\|$ for
    all $(Z_1,N_1),(Z_2,N_2)\in\mathcal U_Z\times\mathcal U_N$. Suppose that $\mathcal{E}(Z,N)$ in
    \cref{eq:tildeBG_operator} is small such that
    $\delta=\|\tilde{\mathbb{L}}_{(Z,N)}^{-1}(\mathcal{E}(Z,N),0)\|$ satisfies $h:=2\kappa\gamma\delta\leq1$ and $B((Z,N),\frac{2\delta}{1+\sqrt{1-h}})\subseteq\mathcal U_Z\times\mathcal U_N$, where
    $B((Z,N),r)=\{(\hat Z,\hat N):\|(\hat Z,\hat N)-(Z,N)\|<r\}$ is the open ball centered at $(Z,N)$ with
    radius $r$. Then there exists a unique invariant pair $(\tilde{Z},\tilde{N})$ of $\tilde{B}(\cdot)$ in
    $B((Z,N),\frac{1+\sqrt{1-h}}{\kappa\gamma})\cap(\mathcal U_Z\times\mathcal U_N)$ (if $h<1$) or in
    $\overline{B((Z,N),\frac{1}{\kappa \gamma})}$ (if $h=1$) such that
    $\|(\tilde{Z}-Z,\tilde{N}-N)\|\leq\frac{2\delta}{1+\sqrt{1-h}}$.
\end{lemma}

We now explain the assumptions in this lemma. Since $(Z,N)$ is assumed to be a simple
invariant pair of $B(\cdot)$, it follows from \cref{lem:L} that $\mathbb{L}_{(Z,N)}$ is invertible. By
\cref{eq:tildeL-L}, for $\|E_i\|\rightarrow 0$, we have
$\|\tilde{\mathbb{L}}_{(Z,N)}-\mathbb{L}_{(Z,N)}\|\rightarrow 0$. Therefore, the invertibility of
$\tilde{\mathbb{L}}_{(Z,N)}$ can be guaranteed when the
$\|E_i\|\rightarrow 0$ are sufficiently small. Since the
functions $f_i$ are holomorphic, it is
from \cite[Lemma 4.5]{SzyldXue2014} that $\tilde{\mathbb{L}}_{(Z,N)}$ is Lipschitz continuous in the
neighborhood $\mathcal U_Z\times \mathcal U_N$. This lemma is established by applying
the Newton--Kantorovich theorem and $\delta$ is defined as
$\|\tilde{\mathbb{L}}_{(Z,N)}^{-1}(\tilde{\mathcal{B}}(Z,N),\mathcal{G}(Z,N))\|$; see
\cite{GraggTapia1974,Ortega1968,SzyldXue2014}. Since $(\mathcal{B}(Z,N),\mathcal{G}(Z,N))=(0,0)$, we have
$\delta=\|\tilde{\mathbb{L}}_{(Z,N)}^{-1}(\mathcal{E}(Z,N),0)\|$. Furthermore,
\begin{equation}\label{eq:norm_E_ZN}
    \|\mathcal E(Z,N)\|\leq\sum_{i=1}^k \|E_i\|\|Zf_i(N)\|.
\end{equation}
Thus, for $\|E_i\|\rightarrow 0$ sufficiently small, the condition $h\leq 1$ is fulfilled.

\begin{remark}\label[remark]{rem:tildel_l}
The invariant pair $(\tilde{Z},\tilde{N})$ of $\tilde{B}(\cdot)$
obtained in this way satisfies the operator equation $\mathcal
    G(\tilde{Z},\tilde{N})=0$, which means that $\mathcal{V}_{\tilde{l}}(\tilde{Z},\tilde{N})$ is of full column rank. Hence, $(\tilde{Z},\tilde{N})$ is a minimal invariant pair of $\tilde{B}(\cdot)$ and its minimality index $l_{\tilde{Z}}$ satisfies
    \begin{equation}\label{eq:tildel_leq_l}
        l_{\tilde{Z}}\leq \tilde{l}.
    \end{equation}
    Moreover, by the definition of $\delta$ and \cref{lem:ritzpairs_perturb}, we have
    \begin{equation}\label{eq:tildeZN-ZN}
        \|\tilde Z-Z\|, \|\tilde N-N\|\leq 2\delta\leq 2\|\tilde{\mathbb{L}}_{(Z,N)}^{-1}\|\|\mathcal{E}(Z,N)\|.
    \end{equation}
\end{remark}

Applying this lemma and above analysis to our context,
we can establish the following results.

\begin{theorem}\label{thm:con_tildeZN-ZN}
    Under the conditions of \cref{lem:ritzpairs_perturb}, write  $C_N:=\sum_{i=1}^k(\|f_i(N)\|+\|\mathbb{D}f_{i(N)}\|)$ and $\eta:=\max_{1\leq i\leq k}\|E_i\|$. Then if
    \begin{equation}\label{eq:conv_condition}
        \eta C_N\|\mathbb{L}_{(Z,N)}^{-1}\|<1,
    \end{equation}
    there exists a unique minimal invariant pair $(\tilde{Z},\tilde{N})$ of $B(\cdot)+E(\cdot)$ with the minimality index $l_{\tilde{Z}}\leq \tilde{l}$ such that
    \begin{equation}\label{eq:conv_tildeZN-ZN}
        \|\tilde{Z}-Z\|, \|\tilde{N}-N\|\leq\frac{2\eta C_N\|\mathbb{L}_{(Z,N)}^{-1}\|}{1-\eta C_N\|\mathbb{L}_{(Z,N)}^{-1}\|}.
    \end{equation}
\end{theorem}
\begin{proof}
    We can write $\tilde{\mathbb{L}}_{(Z,N)}=\mathbb{L}_{(Z,N)}\left [I+\mathbb{L}_{(Z,N)}^{-1}(\tilde{\mathbb{L}}_{(Z,N)}-\mathbb{L}_{(Z,N)})\right ]$, where $I$ is the identity operator. Write $K=\mathbb{L}_{(Z,N)}^{-1}(\tilde{\mathbb{L}}_{(Z,N)}-\mathbb{L}_{(Z,N)})$.
    By the column orthonormality of $\mathcal{V}_{\tilde{l}}(Z,N)$, we have
    $\|Z\|\leq 1$. Combining this with \cref{eq:tildeL-L,eq:conv_condition} yields $\|K\|\leq\eta C_N\|\mathbb{L}_{(Z,N)}^{-1}\|<1$. Hence, $I+K$ is invertible and
    \begin{equation*}
        \|(I+K)^{-1}\|\leq\frac{1}{1-\|K\|}\leq\frac{1}{1-\eta C_N\|\mathbb{L}_{(Z,N)}^{-1}\|}.
    \end{equation*}
    Since $\tilde{\mathbb{L}}^{-1}_{(Z,N)}=(I+K)^{-1}\mathbb{L}^{-1}_{(Z,N)}$, from the above
    bound, we obtain
    \begin{equation*}
        \|\tilde{\mathbb{L}}^{-1}_{(Z,N)}\|\leq\frac{\|\mathbb{L}_{(Z,N)}^{-1}\|}{1-\eta C_N\|\mathbb{L}_{(Z,N)}^{-1}\|}.
    \end{equation*}
    Combining this bound with \cref{eq:norm_E_ZN,eq:tildeZN-ZN} yields \cref{eq:conv_tildeZN-ZN}.
\end{proof}

\begin{remark}\label[remark]{rem:L}
    It is seen from \cref{eq:Ez} and the definition of $E_i$ in \cref{eq:E_i} that $\eta=O(\epsilon)$  tends to zero as $\epsilon\to0$.
    Thus, if both $\|\mathbb{L}^{-1}_{(Z,N)}\|$ and $C_N$ are uniformly bounded with respect to $\epsilon$,
    \cref{eq:conv_tildeZN-ZN} shows the linear convergence of $\tilde{Z}$
    to $Z$ and $\tilde N$ to $N$:
    \begin{equation}\label{eq:estimate}
        \|\tilde{Z}-Z\|, \|\tilde{N}-N\|=O(\epsilon).
    \end{equation}
     Assume that $\|\mathbb{L}^{-1}_{(Z,N)}\|$ is uniformly bounded by a constant $\alpha$:
    \begin{equation}\label{eq:bound_alpha}
        \|\mathbb{L}^{-1}_{(Z,N)}\|\leq\alpha<\infty,
    \end{equation}
which is called the uniform positiveness condition. By analogy to the singular values of a nonsingular
matrix, \cref{eq:bound_alpha} indicates that the smallest singular value of $\mathbb{L}_{(Z,N)}$ is
bounded below by the positive constant $\frac{1}{\alpha}$. Szyld and Xue \cite{SzyldXue2014} state
that the more poorly is the separation of the eigenvalues of $N$ from the rest of $B(\cdot)$,
the larger $\|\mathbb{L}_{(Z,N)}^{-1}\|$ could be. However, $\|\mathbb{L}_{(Z,N)}^{-1}\|$ is
not determined solely by the separation. For a given subspace $\mathcal{W}_\epsilon$, $\|\mathbb{L}_{(Z,N)}^{-1}\|$ may be large even if the
separation is not small.
\end{remark}

The following theorem shows that once the uniform positiveness condition \cref{eq:bound_alpha} is met,
$\|N\|$ is uniformly bounded as $\epsilon\to 0$, which guarantees that $C_N$ defined in
\cref{thm:con_tildeZN-ZN} is uniformly bounded.

\begin{theorem}\label{thm:norm_N}
    Assume that the uniform positiveness condition \cref{eq:bound_alpha} holds, and let $c:=\underset{z\in\Omega}{\inf}|z|$. Then, for sufficiently small $\epsilon$,
    \begin{equation}\label{eq:norm_N}
       \|N\|\leq c+\alpha m^{\frac{3}{2}}
    \end{equation}
    and $C_N$ in \cref{eq:conv_condition} is uniformly bounded as $\epsilon\to0$.
\end{theorem}
\begin{proof}
    Let the Schur decomposition of $N$ be
    \begin{equation}\label{eq:norm_N_decom}
        N=U_NT_NU_N^H\ \text{\ with\ }\ T_N=D_N+R_N,
    \end{equation}
    where $D_N$ is diagonal and $R_N$ is strictly upper triangular. Since the eigenvalues of $N$ converge unconditionally to those of $L$ as $\epsilon\to 0$ and the eigenvalues of $L$ lie in $\Omega$, for sufficiently small $\epsilon$, we have
    \begin{equation}\label{eq:norm_N_D}
        \|D_N\|\leq c.
    \end{equation}

    We next bound $\|R_N\|$. Note that, by construction, $(Z,N)$ is a minimal invariant pair of
    $B(\cdot)$. For any $K\in\mathbb{C}^{m\times m}$ and  $\tau$ sufficiently small such that $I+\tau K$
    is invertible, define $Z(\tau)=Z(I+\tau K),\ N(\tau)=(I+\tau K)^{-1}N(I+\tau K)$. By \cref{lem:kre},
    $(Z(\tau),N(\tau))$ is also a minimal invariant pair of $B(\cdot)$ for $\tau$ sufficiently small.
    Therefore,
    \begin{equation}\label{eq:B_ZtNt}
       \mathcal{B}(Z(\tau),N(\tau))=0.
    \end{equation}
    Differentiating \cref{eq:B_ZtNt} with respect to $\tau$ and letting it be zero yield
    \begin{equation*}
         0=\left.\frac{\mathrm{d}}{\mathrm{d}\tau}\mathcal{B}(Z(\tau),N(\tau))\right|_{\tau=0}=\mathbb{D}\mathcal{B}_{(Z,N)}(\left.Z'(\tau)\right|_{\tau=0},\left.N'(\tau)\right|_{\tau=0}).
    \end{equation*}
    Since $\left.\frac{\mathrm{d}}{\mathrm{d}\tau}(Z(\tau),N(\tau))\right|_{\tau=0}=(ZK,NK-KN)$, we obtain
    \begin{equation}\label{eq:norm_N_1}
       \mathbb{D}\mathcal{B}_{(Z,N)}(ZK,NK-KN)=0.
    \end{equation}
    Note that
    \begin{equation*}
        \mathbb{D}N^i(NK-KN)=\sum_{j=0}^{i-1}N^j(NK-KN)N^{i-1-j}=N^iK-KN^i.
    \end{equation*}
It follows from the definition of $\mathbb{D}\mathcal{G}_{(Z,N)}$ in \cref{eq:BG_Frechet} that
    \begin{align*}
        \mathbb{D}\mathcal{G}_{(Z,N)}(ZK,NK-KN)&=G_0^HZK+\sum_{i=1}^{\tilde{l}-1}G_i^H(ZKN^i+Z(N^iK-KN^i))\\
        &=(G_0^HZ+G_1^HZN+\cdots+G_{\tilde{l}-1}^HZN^{\tilde{l}-1})K\\
        &=G^H\mathcal{V}_{\tilde{l}}(Z,N)K.
    \end{align*}
    Since $G^H\mathcal{V}_{\tilde{l}}(Z,N)=I_m$, we obtain
    \begin{equation}\label{eq:norm_N_2}
        \mathbb{D}\mathcal{G}_{(Z,N)}(ZK,NK-KN)=K.
    \end{equation}
    Under the uniform positiveness condition \cref{eq:bound_alpha}, $\mathbb{L}_{(Z,N)}$ is invertible. Therefore, by definition \cref{eq:L} of $\mathbb{L}_{(Z,N)}$ and \cref{eq:norm_N_1,eq:norm_N_2}, we have
    \begin{equation}\label{eq:norm_N_3}
        \mathbb{L}_{(Z,N)}^{-1}(0,K)=(ZK,NK-KN).
    \end{equation}
    Combining this relation with condition \cref{eq:bound_alpha} and
    definition \cref{eq:norm_operator}, we obtain
    \begin{equation}\label{eq:norm_N_4}
        \|NK-KN\|\leq\|(ZK,NK-KN)\|\leq \alpha \|(0,K)\|=\alpha \|K\|.
    \end{equation}
    Choosing $K=U_NK_0U_N^H$ with $K_0:=\operatorname{diag}(1,\ldots,m)$, from \cref{eq:norm_N_decom} we have
    \begin{equation}\label{eq:norm_N_5}
        \|NK-KN\|=\|R_NK_0-K_0R_N\|.
    \end{equation}
    Since $R_NK_0-K_0R_N$ is strictly upper triangular and its $(i,j)$ entry satisfies $(R_NK_0-K_0R_N)_{ij}=(j-i)(R_N)_{ij}$, $i<j$, we obtain
    \begin{equation}\label{eq:norm_N_6}
        \|R_N\|_F\leq\|R_NK_0-K_0R_N\|_F\leq \sqrt{m}\|R_NK_0-K_0R_N\|,
    \end{equation}
    where $\|\cdot\|_F$ is the F-norm of a matrix. Therefore, by \cref{eq:norm_N_4,eq:norm_N_5,eq:norm_N_6}, we have
    \begin{equation}\label{eq:norm_N_R}
        \|R_N\|\leq\|R_N\|_F\leq\sqrt{m}\|NK-KN\|\leq\alpha\sqrt{m}\|K\|=\alpha m^{\frac{3}{2}}
    \end{equation}
    as $\|K\|=\|K_0\|=m$.
    Combining \cref{eq:norm_N_D,eq:norm_N_R} proves $\|N\|\leq c+\alpha m^{\frac{3}{2}}$.
    Hence, $\|N\|$ is uniformly bounded as $\epsilon\to 0$. Since the functions $f_i$ are analytic, $C_N$ in \cref{eq:conv_condition} is also uniformly bounded as $\epsilon\to 0$.
\end{proof}

\begin{remark}\label[remark]{rem:identical}
\cref{thm:perturbation} has proved that $\tilde{B}(\cdot)$ has a minimal invariant pair $(Y,L)$
 with $Y$ defined in \cref{eq:X_decomp}, and
\cref{thm:ritzvalue_con} and \cref{thm:order of conv} have shown that the eigenvalues of $N$ converge to
those of $L$ and $N\rightarrow L$
as $\epsilon\to0$. By \cref{thm:con_tildeZN-ZN} and the above analysis, under the uniform
positiveness condition \cref{eq:bound_alpha}, there exists a unique minimal invariant pair $(\tilde{Z},\tilde{N})$ of
$\tilde{B}(\cdot)$ with the minimality index $l_{\tilde{Z}}$ that satisfies \cref{eq:conv_tildeZN-ZN} as $\epsilon \to 0$; by \cref{lem:sigma_ritzvalue}, the eigenvalues of $N$ converge to those of $\tilde{N}$.
Consequently, the eigenvalues of $\tilde{N}$ converge to those of $L$. Relations
\cref{eq:tildeL-L,eq:bound_alpha} show that the eigenvalues of $\tilde{N}$ are isolated from the other
eigenvalues of $\tilde{B}(\cdot)$ for $\epsilon$ sufficiently small,
which, together with the uniqueness of $\tilde{N}$,
indicates that they must coincide with the eigenvalues of $L$.
Thus, by \cref{lem:kre}, there exists an invertible matrix $S$ such
that $\tilde{N}=S^{-1}LS$ and $\tilde{Z}=YS$. Since invertible
transformations do not change the minimality index, the minimality indices $l_{\tilde{Z}}$ of $(\tilde Z,\tilde N)$ and $l_*$ of $(Y,L)$ are equal:
\begin{equation}\label{eq:tildel_equal_l*}
    l_{\tilde{Z}}=l_*.
\end{equation}
\end{remark}

Having done the above, we are able to establish the convergence result on the Ritz pair $(\tilde X,N)$.

\begin{theorem}\label{thm:ritzpair}
    Under the uniform positiveness condition \cref{eq:bound_alpha}, there exists an invertible matrix $S$
    such that, as $\epsilon\to0$, the minimal invariant pair $(ZS^{-1},SNS^{-1})$ of $B(\cdot)$ with the
    minimality index $\tilde{l}$ converges to $(Y,L)$ with $Y$ defined in \cref{eq:X_decomp}, and
    the Ritz pair $(\tilde{X}S^{-1},SNS^{-1})$, where $\tilde{X}:=W_\epsilon Z$, also with the minimality index $\tilde{l}$,
    converges to the minimal invariant pair $(X,L)$ of $T(\cdot)$ with the minimality index $l_*$, and the errors satisfy
    \begin{equation}\label{ritzerror}
    \|SNS^{-1}-L\|,\ \|W_{\epsilon}ZS^{-1}-X\|=O(\epsilon).
    \end{equation}
     Moreover,
    $\tilde{l}=l_*$ for $\epsilon$ sufficiently small.
\end{theorem}

\begin{proof}
    Under the uniform positiveness condition \cref{eq:bound_alpha}, \cref{thm:con_tildeZN-ZN},
    \cref{eq:estimate} and
    \cref{rem:identical} have shown that there exists an invertible matrix $S$ such that
    \begin{equation}\label{eq:thm_ritzpair_1}
        \|Z-\tilde Z\|, \|N-\tilde N\|=O(\epsilon),
    \end{equation}
    where $\tilde Z=YS$ and $\tilde N=S^{-1}LS$.

Since
\begin{eqnarray*}
\|ZS^{-1}-Y\|&=&\|(Z-\tilde Z)S^{-1}\|\leq \|Z-\tilde Z\|\|S^{-1}\|,\\
\|SNS^{-1}-L\|&=&\|S(N-\tilde N)S^{-1}\|\leq \|S\|\|S^{-1}\|\|N-\tilde N\|,
\end{eqnarray*}
it follows from \cref{eq:thm_ritzpair_1} that
  \begin{equation}\label{eq:thm_ritzpair_11}
        \|ZS^{-1}-Y\|,\|SNS^{-1}-L\|=O(\epsilon).
  \end{equation}
    Thus, the Ritz pair $(W_{\epsilon}ZS^{-1},SNS^{-1})$ converges to $(W_\epsilon Y,L)$
    and
    $$
    \|W_{\epsilon}ZS^{-1}-W_\epsilon Y\|=O(\epsilon).
    $$
By \cref{eq:X_QR,eq:X_decomp,eq:Y and Y_perp,eq:norm_Y_perp}, we obtain
\begin{equation}\label{eq:norm of W_perpY_perp}
    \|W_\epsilon Y-X\|=\|W_{\epsilon,\perp} Y_\perp\|=\|Y_{Q_x,\perp}R_x\Pi^H\|\leq\epsilon\|R_x\Pi^H\|=\epsilon\|X\|\leq\epsilon,
\end{equation}
where the last inequality exploits the fact $\|X\|\leq 1$ because of the column orthonormality of $\mathcal{V}_{l_*}(X,L)$. The above two relations yield
$$
\|W_{\epsilon}ZS^{-1}-X\|=O(\epsilon).
$$
This result and \cref{eq:thm_ritzpair_11} are \cref{ritzerror}.

    Since the minimality index of $(Z,N)$ is $\tilde{l}$ and the columns of $W_\epsilon$ are orthonormal, the minimality index of the Ritz pair $(\tilde{X}S^{-1},SNS^{-1})$ is $\tilde{l}$. As $(\tilde{X}S^{-1},SNS^{-1})$ converges to $(X,L)$, the continuity of singular values and $\sigma_m(\mathcal{V}_{l_*}(X,L))>0$ mean that $\sigma_m(\mathcal{V}_{l_*}(\tilde{X}S^{-1},SNS^{-1}))>0$ for $\epsilon$ sufficiently small. Hence, $\tilde{l}\leq l_*$ for $\epsilon$ sufficiently small. It then follows from \cref{eq:tildel_leq_l,eq:tildel_equal_l*} that $\tilde{l}=l_*$  as $\epsilon\to 0$.
\end{proof}

In the sequel, we assume that the required invertible transformations have
already been applied, and thus speak of the convergence of the resulting $(\tilde{X},N)$ to $(X,L)$.
Next we present more quantitative convergence results on $(\tilde X,N)$.

\begin{theorem}\label{thm:ritzpair_conv_rate}
    Under the uniform positiveness condition \cref{eq:bound_alpha},
    assume that $\epsilon<1/\sqrt{1+C_T^2C_N^2\alpha^2}$ is sufficiently small so that the conditions in
    \cref{lem:ritzpairs_perturb} are satisfied, and write
    $C_T:=\max_{1\leq i\leq k}\|T_i\|$ and $C_N:=\sum_{i=1}^k(\|f_i(N)\|+\|\mathbb{D}f_{i(N)}\|)$. Then
    \begin{align}
        &\|N-L\|\leq 2\alpha C_NC_T\epsilon+O(\epsilon^2)\label{eq:ritzpair_conv_rate1},\\
        &\|\tilde{X}-X\|\leq (1+2\alpha C_NC_T)\epsilon+O(\epsilon^2)\label{eq:ritzpair_conv_rate2}.
    \end{align}
\end{theorem}
\begin{proof}
    By the definition of $E_i$ in \cref{eq:E_i} and \cref{thm:perturbation}, we have
    \begin{equation*}
        \|E_i\|=\|W_\epsilon^HT_iW_{\epsilon,\perp}Y_{Q_x,\perp}P\hat{Y}_{Q_x}^H\|\leq\frac{\epsilon}{\sqrt{1-\epsilon^2}}\|T_i\|,\quad i=1,\ldots,k.
    \end{equation*}
    Thus, for $\eta=\max_{1\leq i\leq k}\|E_i\|$ in \cref{thm:con_tildeZN-ZN}, we have
    $\eta\leq\frac{\epsilon}{\sqrt{1-\epsilon^2}}C_T$.
    For $\epsilon<\frac{1}{\sqrt{1+C_T^2C_N^2\alpha^2}}$, it is from \cref{eq:bound_alpha} that
    condition \cref{eq:conv_condition} is satisfied and \cref{thm:con_tildeZN-ZN} holds:
    \begin{equation}
        \|N-L\|,\|Z-Y\|\leq\frac{2\eta C_N\|\mathbb{L}_{(Z,N)}^{-1}\|}{1-\eta C_N\|\mathbb{L}_{(Z,N)}^{-1}\|}\leq 2\alpha C_NC_T\epsilon+O(\epsilon^2).
    \end{equation}

By \cref{eq:X_decomp} and $\|W_{\epsilon,\perp}Y_\perp\|\leq\epsilon$ in \cref{eq:norm of W_perpY_perp}, we obtain
    \begin{eqnarray*}
        \|\tilde{X}-X\|&=&\|W_\epsilon Z-(W_\epsilon Y+W_{\epsilon,\perp} Y_\perp)\|\\
        &\leq &\|Z-Y\|+\|W_{\epsilon,\perp} Y_\perp\|\\
        &\leq &(1+2\alpha C_NC_T)\epsilon+O(\epsilon^2).
    \end{eqnarray*}
This completes the proof.
\end{proof}

This theorem shows that, under the uniform positiveness condition \cref{eq:bound_alpha}, the Ritz pair
converges to the target minimal invariant pair linearly in $\epsilon$.
The errors are affected by $\|\mathbb{L}_{(Z,N)}^{-1}\|$ and some quantities associated with the NEP.

\cref{thm:ritzvalue_con} has proved the unconditional convergence of the Ritz values without any
additional requirement, but it does not give any error estimates or error bounds for them.
\cref{thm:order of conv} establishes the error estimates for them under the conditions
that (i) the concerning eigenvalues of $T(\cdot)$ are simple, (ii)
$B(\cdot)$ has finitely many eigenvalues, and (iii) the total number of eigenvalues
of $B(\cdot)$ counting multiplicities
does not exceed the order of $B(\cdot)$. These three conditions are restrictive.
Notice in \cref{eq:order of conv} that $m_i$ is the
order of the largest Jordan block of the eigenvalue $\mu_{j_i}$ of
$B(\cdot)$, i.e., the converging Ritz value,
rather than that of $T(\cdot)$. Next we present error estimates for the Ritz values $\mu_{j_i}$
by dropping the afore-mentioned three conditions.

\begin{theorem}\label{thm:errorestimate}
Under the uniform positiveness condition \cref{eq:bound_alpha}, the estimate in
\cref{eq:order of conv} holds for any eigenvalue $\lambda_i\in \Lambda(L)$ and the converging Ritz
value $\mu_{j_i}\in \Lambda(N)$ with $m_i$ in \cref{eq:order of conv} replaced by
the order of the largest Jordan block corresponding to $\lambda_i$ in $L$.
\end{theorem}

\begin{proof}
By applying Corollary 2.7 in \cite{JiaZheng2025} to  \cref{eq:ritzpair_conv_rate1} when
taking $L:=A$ and $N:=\tilde A=L+(N-L)$, it
is straightforward to
obtain \cref{eq:order of conv} with $m_i$ replaced by
the order $m_i$ of the largest
Jordan block associated with $\lambda_i$ in $L$.
\end{proof}

Notice that the above theorems hold by requiring
the uniform positiveness condition \cref{eq:bound_alpha}, which is a sufficient condition for the theorem.

The following result shows  $\mathcal{V}_{l_*}(\tilde{X},N)\rightarrow \mathcal{V}_{l_*}(X,L)$ as $\epsilon\rightarrow 0$ under the uniform positiveness condition.
We emphasize that the minimality index $\tilde{l}$ of $(\tilde{X},N)$ may not equal $l_*$, but we must
have $\tilde{l}=l_*$ once $(\tilde{X},N)$ is sufficiently close to $(X,L)$, as has been proved by
\cref{thm:ritzpair}.

\begin{theorem}\label{thm:mathcalV_conv_rate}
    Under the uniform positiveness condition \cref{eq:bound_alpha}, assume that $\epsilon<1/\sqrt{1+C_T^2C_N^2\alpha^2}$ is sufficiently small so that the conditions in \cref{lem:ritzpairs_perturb} are satisfied, and write $C_T:=\max_{1\leq i\leq k}\|T_i\|$ and $C_N:=\sum_{i=1}^k(\|f_i(N)\|+\|\mathbb{D}f_{i(N)}\|)$. Then
    \begin{equation}\label{eq:mathcalV_conv_rate}
        \|\mathcal{V}_{l_*}(\tilde{X},N)-\mathcal{V}_{l_*}(X,L)\|\leq C_{\mathcal{V}}\epsilon+O(\epsilon^2),
    \end{equation}
    where $C_{\mathcal{V}}:=\left(\sum_{j=0}^{l_*-1}\left((1+2\alpha C_NC_T)\|L\|^j+2j\alpha C_NC_T\|L\|^{j-1}\right)^2\right)^{\frac{1}{2}}$.
\end{theorem}
\begin{proof}
    Since the assumptions of \cref{thm:ritzpair_conv_rate} are satisfied, the bounds in \cref{eq:ritzpair_conv_rate1,eq:ritzpair_conv_rate2} hold. Notice that
    \begin{equation}\label{eq:XNj-XLj}
        \tilde{X}N^j-XL^j=(\tilde{X}-X)N^j+X(N^j-L^j),\quad N^j-L^j=\sum_{i=0}^{j-1}N^{j-1-i}(N-L)L^i.
    \end{equation}
    Combining \cref{eq:XNj-XLj} with \cref{eq:ritzpair_conv_rate1,eq:ritzpair_conv_rate2}, we obtain
    \begin{equation}\label{eq:mathcalV_conv_rate1}
        \begin{aligned}
            &\|\tilde{X}N^j-XL^j\|\leq\|\tilde{X}-X\|\|N^j\|+\|X\|\sum_{i=0}^{j-1}\|N^{j-1-i}\|\|N-L\|\|L^i\|\\
            \leq&\left[(1+2\alpha C_NC_T)\|N\|^j+2\alpha C_NC_T\|X\|\sum_{i=0}^{j-1}\|N\|^{j-1-i}\|L\|^i\right]\epsilon+O(\epsilon^2).
        \end{aligned}
    \end{equation}
    By \cref{eq:ritzpair_conv_rate1}, we have $\|N\|=\|L\|+O(\epsilon)$.
    Therefore, \cref{eq:mathcalV_conv_rate1} yields
   $$
        \|\tilde{X}N^j-XL^j\|\leq\left[(1+2\alpha C_NC_T)\|L\|^j+2j\alpha C_NC_T\|L\|^{j-1}\right]\epsilon+O(\epsilon^2).
   $$
    Thus, by the definition of $\mathcal{V}_{l_*}(\tilde{X},N)$ and $\mathcal{V}_{l_*}(X,L)$, we obtain
    {\small \begin{eqnarray*}
            \|\mathcal{V}_{l_*}(\tilde{X},N)-\mathcal{V}_{l_*}(X,L)\|
            &\leq& \left(\sum_{j=0}^{l_*-1}\|\tilde{X}N^j-XL^j\|^2\right)^{\frac{1}{2}}\\
            &\leq&\left[\sum_{j=0}^{l_*-1}\left((1+2\alpha C_NC_T)\|L\|^j+2j\alpha C_NC_T\|L\|^{j-1}\right)^2\right]^{\frac{1}{2}}\epsilon+O(\epsilon^2)\\
            &=&C_{\mathcal{V}}\epsilon+O(\epsilon^2).
   \end{eqnarray*}}
\end{proof}

Let $\mathcal{R}(\mathcal{V}_{l_*}(\tilde{X},N))$ and $\mathcal{R}(\mathcal{V}_{l_*}(X,L))$ denote the subspaces spanned by the columns of $\mathcal{V}_{l_*}(\tilde{X},N)$ and $\mathcal{V}_{l_*}(X,L)$, respectively. We present the following results.

\begin{theorem}\label{thm:sinV_tildeV}
Under the uniform positiveness condition \cref{eq:bound_alpha}, assume that $\epsilon<1/\sqrt{1+C_T^2C_N^2\alpha^2}$ is sufficiently small so that the conditions in \cref{lem:ritzpairs_perturb} are satisfied, and write $C_T:=\max_{1\leq i\leq k}\|T_i\|$,  $C_N:=\sum_{i=1}^k(\|f_i(N)\|+\|\mathbb{D}f_{i(N)}\|)$ and $C_{\mathcal{V}}$ as in \cref{thm:mathcalV_conv_rate}. Then
    \begin{equation}
        \sin\angle(\mathcal{R}(\mathcal{V}_{l_*}(X,L)),\mathcal{R}(\mathcal{V}_{l_*}(\tilde{X},N)))\leq C_{\mathcal{V}}\epsilon+O(\epsilon^2).
    \end{equation}
If
$\sin\angle(\mathcal{R}(\mathcal{V}_{l_*}(X,L)),\mathcal{R}(\mathcal{V}_{l_*}(\tilde{X},N)))=O(\epsilon)<1$, then $\tilde{X}$ converges to $X$ as $\epsilon\to0$.
\end{theorem}

\begin{proof}
    Note that $\mathcal{V}_{l_*}(X,L)$ is column orthonormal. Write $V=\mathcal{V}_{l_*}(X,L)$ and
    $\tilde{V}=\mathcal{V}_{l_*}(\tilde{X},N)$. Let $Q_{\tilde{V}}$ be a matrix whose columns form an
    orthonormal basis of $\mathcal{R}(\tilde{V})$. Then, by \cref{eq:epsilon}, we have
    \begin{equation}
        \sin\angle(\mathcal{R}(V),\mathcal{R}(\tilde{V}))=\|(I-Q_{\tilde{V}}Q_{\tilde{V}}^H)V\|
        =\|(I-Q_{\tilde{V}}Q_{\tilde{V}}^H)(V-\tilde{V})\|\leq\|V-\tilde{V}\|.
    \end{equation}
    It therefore follows from \cref{eq:mathcalV_conv_rate} that
    \begin{equation}\label{eq:sinV_tildeV}
        \sin\angle(\mathcal{R}(V),\mathcal{R}(\tilde{V}))\leq C_{\mathcal{V}}\epsilon+O(\epsilon^2).
    \end{equation}
    On the other hand, suppose that $\sin\angle(\mathcal{R}(V),\mathcal{R}(\tilde{V}))=O(\epsilon)<1$. Then $\tilde{V}^\dagger V$ is invertible. Take
    \begin{equation}\label{eq:S}
        S^{-1}=\tilde{V}^\dagger V.
    \end{equation}
    Then
    \begin{equation}\label{eq:inverse_sinV_tildeV}
        \|X-\tilde{X}S^{-1}\|\leq\|V-\tilde{V}S^{-1}\|=\|(I-\tilde{V}\tilde{V}^{\dagger})V\|=\sin\angle(\mathcal{R}(V),\mathcal{R}(\tilde{V}))=O(\epsilon).
    \end{equation}
    Hence, $\tilde{X}$ converges to $X$ up to the invertible transformation $S$ as $\epsilon\to0$.
\end{proof}

As $\epsilon\to0$, it could happen that $\mathbb{L}_{(Z,N)}$ becomes (nearly) singular, thereby causing that the uniform positiveness condition \cref{eq:bound_alpha} may not be satisfied.
The following theorem shows that $\|\mathbb{L}_{(Z,N)}^{-1}\|$ is unbounded if the separation of the
eigenvalues of $N$ from the rest of $B(\cdot)$ tends to zero as $\epsilon\to0$. Thus, the uniform
positiveness condition \cref{eq:bound_alpha} is not always met, i.e., $\alpha$ may be arbitrarily large,
similar to the Rayleigh--Ritz method for the linear eigenvalue problem \cite{JiaStewart2001}.

\begin{theorem}\label{thm:gap and L}
    Let $(Z_{\epsilon},N_{\epsilon})$ be a minimal invariant pair of $B(\cdot)=W_\epsilon^HT(\cdot)W_\epsilon$.
    If the separation of the eigenvalues of $N_{\epsilon}$ from the rest of $B(\cdot)$ tends to zero as $\epsilon\to0$,
    the uniform positiveness condition \cref{eq:bound_alpha} does not hold.
\end{theorem}

\begin{proof}
    We use proof by contradiction. Suppose that the uniform positiveness condition \cref{eq:bound_alpha}
    holds. Then by \cref{thm:norm_N}, there exists a constant $c>0$ such that $\|N_{\epsilon}\|\leq c$ for
    $\epsilon$ sufficiently small. Assume that $\mathcal{V}_m(Z_{\epsilon},N_{\epsilon})$ has orthonormal
    columns, so that $\|Z_{\epsilon}\|\leq1$. Hence, there exist convergent subsequences
    $\{Z_{\epsilon_j}\}$, $\{N_{\epsilon_j}\}$ and $\{W_{\epsilon_j}\}$ such that
    \begin{equation}\label{eq:thm5.11_1}
        \lim_{j\to\infty}(Z_{\epsilon_j},N_{\epsilon_j})=(Z_*,N_*),\quad \lim_{j\to\infty}W_{\epsilon_j}=W_*.
    \end{equation}
    Write $B_{\epsilon_j}(\lambda)=W_{\epsilon_j}^HT(\lambda)W_{\epsilon_j}=\sum_{i=1}^k W_{\epsilon_j}^HT_iW_{\epsilon_j}f_i(\lambda)$. Since $(Z_{\epsilon_j},N_{\epsilon_j})$ is a minimal invariant pair of $B_{\epsilon_j}(\cdot)$, it follows from \cref{eq:B_YL} that $\sum_{i=1}^k W_{\epsilon_j}^H T_iW_{\epsilon_j}Z_{\epsilon_j}f_i(N_{\epsilon_j})=0$. Taking the limit as $j\to\infty$, we obtain
    \begin{equation}\label{eq:thm5.11_2}
        \sum_{i=1}^k W_*^H T_iW_*Z_*f_i(N_*)=0.
    \end{equation}
    Define $B_*(\lambda)=\sum_{i=1}^k W_*^HT_iW_*f_i(\lambda)$. Then by \cref{eq:thm5.11_2,eq:B_YL}, $(Z_*,N_*)$ is a minimal invariant pair of $B_*(\cdot)$.

    Since the separation of the eigenvalues of $N_{\epsilon}$ from the rest of $B(\cdot)$ tends to zero as
    $\epsilon\to0$, there exists $\mu_{\epsilon_j}\in\Lambda(N_{\epsilon_j})$ and
    $\nu_{\epsilon_j}\in\Lambda(B_{\epsilon_j})\setminus\Lambda(N_{\epsilon_j})$ such that
    $|\mu_{\epsilon_j}-\nu_{\epsilon_j}|\to0$ as $j\to\infty$. It follows from $\|N_{\epsilon_j}\|\leq c$
    that $\{\mu_{\epsilon_j}\}$ is bounded. Hence, there exists a convergent subsequence of
    $\{\mu_{\epsilon_j}\}$, denoted still by $\{\mu_{\epsilon_j}\}$, such that
    $\lim_{j\to\infty}\mu_{\epsilon_j}=\mu_*\in\Lambda(N_*)$ and thus
    \begin{equation}\label{eq:thm5.11_3}
        \lim_{j\to\infty}\nu_{\epsilon_j}=\mu_*.
    \end{equation}

    Suppose that the algebraic multiplicity of $\mu_*$ as an eigenvalue of $N_*$ is $q$. There exists an
    open disk $\mathcal{D}$ such that $\mathcal{D}\cap\Lambda(N_*)=\{\mu_*\}$ and there is no other
    eigenvalue of $B_*(\cdot)$ in $\mathcal{D}$ and $\partial \mathcal{D}$. Since
    $\lim_{j\to\infty}N_{\epsilon_j}=N_*$,
    $|\det(\lambda I-N_{\epsilon_j})-\det (\lambda I-N_*)| \to 0$ uniformly on $\partial \mathcal{D}$.
    Hence, it follows from Rouché's theorem \cite[p.~153]{Ahlfors1979} that there exists a constant $j_1$
    such that for $j>j_1$, $N_{\epsilon_j}$ has exactly $q$ eigenvalues $\mu_{\epsilon_j}$
    in $\mathcal{D}$. By
    \cref{eq:thm5.11_3}, there exists a constant $j_2$ such that for $j>j_2$, $\nu_{\epsilon_j}\in
    \mathcal{D}$. Note that $\nu_{\epsilon_j}\in\Lambda(B_{\epsilon_j})\setminus\Lambda(N_{\epsilon_j})$.
    Therefore, for $j>\max\{j_1,j_2\}$, $B_{\epsilon_j}(\cdot)$ has at least $q+1$ eigenvalues in
    $\mathcal{D}$. By \cref{eq:thm5.11_1} and the definition of $B_{\epsilon_j}(\cdot)$ and $B_*(\cdot)$,
    $| \det(B_{\epsilon_j}(\lambda))-\det (B_*(\lambda))| \to 0$ uniformly on $\partial \mathcal{D}$.
    Hence, it follows from Rouché's theorem \cite[p.~153]{Ahlfors1979} that there exists a constant $j_3$
    such that for $j>j_3$, $B_{\epsilon_j}(\cdot)$ and $B_*(\cdot)$ have the same number of eigenvalues in
    $\mathcal D$. Therefore, the algebraic multiplicity of $\mu_*$ as an eigenvalue of $B_*(\cdot)$ is at
    least $q+1$, so that the algebraic multiplicity of $\mu_*$ as an eigenvalue of $N_*$ is strictly
    smaller than that of $\mu_*$ as an eigenvalue of $B_*(\cdot)$, which means that $(Z_*,N_*)$ is not a
    simple invariant pair of $B_*(\cdot)$. As a result, by \cref{lem:L}, $\mathbb{L}_{(Z_*,N_*)}$ is
    singular.

    On the other hand, the continuity of the Fréchet derivatives in \cref{eq:L} and \cref{eq:thm5.11_1} indicate
    that $\lim_{j\to\infty}\mathbb{L}_{(Z_{\epsilon_j},N_{\epsilon_j})}=\mathbb{L}_{(Z_*,N_*)}$. Hence,
    \begin{equation}
        \lim_{j\to\infty}\sigma_{\min}(\mathbb{L}_{(Z_{\epsilon_j},N_{\epsilon_j})})=\sigma_{\min}(\mathbb{L}_{(Z_*,N_*)})=0,
    \end{equation}
    i.e., $\|\mathbb{L}^{-1}_{(Z_{\epsilon_j},N_{\epsilon_j})}\|\to\infty$ as $j\to\infty$. Thus, the uniform positiveness condition \cref{eq:bound_alpha} fails to hold.
\end{proof}

Even if $\mathcal{W}_\epsilon$ is a perfect projection subspace,
$\mathcal{X}\subseteq\mathcal{W}_\epsilon$, i.e., $\epsilon=0$,
it might be possible that $(Z,N)$ is not a simple invariant pair of $B(\cdot)$. If so,
$\mathbb{L}_{(Z,N)}$ is not invertible, causing that \cref{eq:bound_alpha} is not satisfied. As a matter of
fact, up to invertible transformations, $(Z,N)$ may not be unique and thus $(\tilde{X},N)$ is not unique,
leading to the failure of the method; even when $(Z,N)$ is simple and thus $(\tilde{X},N)$ is unique up to
invertible transformations, the eigenvalues of $N$ may be arbitrarily close to some other eigenvalue(s) of
$B(\cdot)$. Consequently, by \cref{thm:gap and L}, \cref{eq:bound_alpha} is not satisfied. In this
situation, $\tilde{X}$ may be poor and even approximate $X$ with little accuracy. We now construct examples
to illustrate these phenomena.

\begin{example}\label[example]{example1}
    Consider the NEP $T(\lambda)x=0$ with
    \begin{equation}\label{eq:ex_T}
        T(\lambda)=\begin{bmatrix}
        (\lambda-1)+(\lambda-1)^2&-1&0&0\\0&\lambda-1&0&0\\0&0&\lambda-1&1\\0&0&-1&\lambda-1
    \end{bmatrix}.
    \end{equation}
    Since $\det(T(\lambda))=\lambda(\lambda-1)^2((\lambda-1)^2+1)$, $T(\cdot)$ has
    two real eigenvalues $1$ and $0$. The algebraic multiplicity and geometric multiplicity of the eigenvalue
    1 are 2 and 1, respectively, and those of the eigenvalue 0 are 1; see \cite{GuettelTisseur2017} for the
    definitions of algebraic and geometric multiplicities of an eigenvalue. Suppose that we want to
    compute the minimal invariant pair
    \begin{equation}\label{eq:ex_XL}
        (X,L)=\left(\begin{bmatrix}
        1&0\\0&1\\0&0\\0&0
    \end{bmatrix},\begin{bmatrix}
        1&1\\0&1
    \end{bmatrix}\right).
    \end{equation}
    We generate the subspace $\mathcal{W}$ by the orthonormal matrix
    \begin{equation}\label{eq:ex_W}
        W=\begin{bmatrix}
        1&0&0\\0&1&0\\0&0&1\\0&0&0
    \end{bmatrix},
    \end{equation}
    which contains the columns of the desired $X$ exactly, i.e., $\epsilon=0$. The resulting projected matrix-valued function is
    \[B(\lambda)=W^HT(\lambda)W=\begin{bmatrix}
        (\lambda-1)+(\lambda-1)^2&-1&0\\0&\lambda-1&0\\0&0&\lambda-1
    \end{bmatrix},
    \]
    whose eigenvalue $1$ has
    algebraic multiplicity $3$ and geometric multiplicity $2$, and both of them are not equal to the
    counterparts of the eigenvalue 1 of $T(\cdot)$. The minimal invariant pair corresponding to a double
    eigenvalue 1 of $B(\cdot)$ is not simple and
    non-unique. Since there is no clue indicating which invariant pair should be selected,
    we could take $(Z,N)$ to be
    \[\left(\begin{bmatrix}
        1&0\\0&1\\0&0\\
    \end{bmatrix},\begin{bmatrix}
        1&1\\0&1
    \end{bmatrix}\right)\quad \text{or}\quad \left(\begin{bmatrix}
        1&0\\0&0\\0&1\\
    \end{bmatrix},\begin{bmatrix}
        1&0\\0&1
    \end{bmatrix}\right).
    \]
The Ritz pair $(\tilde X,N)$ corresponding to the first choice is exactly $(X,L)$, the desired minimal
invariant pair in \cref{eq:ex_XL}.
    If the latter pair is unfortunately chosen, the resulting Ritz pair is
    \[(\tilde{X},N)=\left(\begin{bmatrix}
        1&0\\0&0\\0&1\\0&0
    \end{bmatrix},\begin{bmatrix}
        1&0\\0&1
    \end{bmatrix}\right),
    \]
    which is not the desired one in \cref{eq:ex_XL}. Therefore, for this choice of $(Z,N)$,
    the Rayleigh--Ritz method fails to obtain the desired $(X,L)$ even when $\epsilon=0$.

    This example shows that, even if the subspace $\mathcal{W}$ contains the desired invariant pair exactly,
    the invariant pair $(Z,N)$ of $B(\cdot)$ may not be simple,
    causing that the uniform positiveness condition \cref{eq:bound_alpha} is not satisfied and the method
    may fail.
\end{example}

\begin{example}\label[example]{example2}
    For the NEP \cref{eq:ex_T}, we still compute the minimal invariant pair $(X,L)$ in \cref{eq:ex_XL} but
    now with $\epsilon>0$ sufficiently small.
    We generate a sequence of subspaces $\mathcal{W}_\epsilon$ by the orthonormal matrices
    \[W_\epsilon=\begin{bmatrix}
        1&0&0\\0&\sqrt{1-\epsilon^2}&0\\0&0&1\\0&\epsilon&0
    \end{bmatrix},\]
    and thus $W_{\epsilon,\perp}=\begin{bmatrix}
    0&-\epsilon&0&\sqrt{1-\epsilon^2}
    \end{bmatrix}^H$. Notice that $\|W_{\epsilon,\perp}^HX\|=\epsilon$, and the resulting projected matrix-valued function is
    \[B(\lambda)=W_\epsilon^HT(\lambda)W_\epsilon=\begin{bmatrix}
        (\lambda-1)+(\lambda-1)^2&-\sqrt{1-\epsilon^2}&0\\
        0&\lambda-1&-\epsilon\\
        0&\epsilon&\lambda-1
    \end{bmatrix}.\]
    Since $\det (B(\lambda))=\lambda(\lambda-1)((\lambda-1)^2+\epsilon^2)$, $B(\cdot)$ has four
    eigenvalues $0$, $1$, $1+\mathrm{i}\epsilon$ and $1-\mathrm{i}\epsilon$, each of which has algebraic
    and geometric multiplicities one. The latter three ones unconditionally converge to the desired
    eigenvalue $1$ of $T(\cdot)$, which confirms \cref{thm:ritzvalue_con},
    and thus the candidate eigenpairs of $B(\cdot)$ are
   {\small \begin{equation*}
        (\mu_1,z_1)=\left(1,\begin{bmatrix}
            1\\0\\0
        \end{bmatrix}\right),\ (\mu_2,z_2)=\left(1+\mathrm{i}\epsilon,\begin{bmatrix}
            \sqrt{1-\epsilon^2}\\
            -\epsilon^2+\mathrm{i}\epsilon\\
            -\epsilon-\mathrm{i}\epsilon^2
        \end{bmatrix}\right),\ (\mu_3,z_3)=\left(1-\mathrm{i}\epsilon,\begin{bmatrix}
            \sqrt{1-\epsilon^2}\\
            -\epsilon^2-\mathrm{i}\epsilon\\
            -\epsilon+\mathrm{i}\epsilon^2
        \end{bmatrix}\right).
    \end{equation*}  }

    If we take $(Z,N)=([z_1,z_2],\begin{bmatrix}
        \mu_1&0\\
        0&\mu_2
    \end{bmatrix})$, then the corresponding Ritz pair is
    \begin{equation*}
        (\tilde{X},N)=\left(\begin{bmatrix}
            1&\sqrt{1-\epsilon^2}\\0&-\epsilon^2\sqrt{1-\epsilon^2}+\mathrm{i}\epsilon\sqrt{1-\epsilon^2}\\0&-\epsilon-\mathrm{i}\epsilon^2\\0&-\epsilon^3+\mathrm{i}\epsilon^2
        \end{bmatrix},\begin{bmatrix}
            1&0\\0&1+\mathrm{i}\epsilon
        \end{bmatrix}\right)
    \end{equation*}
     with the minimality index $\tilde{l}=1$. Here we do not orthonormalize the columns of $\mathcal{V}_{\tilde{l}}(Z,N)$ for
     ease of presentation.
   As $\epsilon\to0$, the second column of $\tilde{X}$ converges to
    $\begin{bmatrix}
     1&0&0&0
    \end{bmatrix}^H$, the same as the first column of $\tilde{X}$, i.e., the two Ritz vectors eventually become
    linearly dependent and approximate the same eigenvector of $T(\cdot)$ corresponding to the eigenvalue $1$.
    Hence, the Ritz pair $(\tilde X,N)$ does not converge to the desired $(X,L)$
    in \cref{eq:ex_XL}. As a matter of fact, it is easily verified that taking any two of $\mu_1,\mu_2$
    and $\mu_3$ to form $N$ leads to the same result.
    The fundamental cause of the above non-convergence is that the uniform positiveness condition is not
    met, as we check below.

    Let
    \[
    G=Z(Z^HZ)^{-1},\qquad
    \Delta Z=\begin{bmatrix}
    0&0\\1&0\\-\mathrm{i}&0
    \end{bmatrix},\qquad \Delta N=\begin{bmatrix}
     \sqrt{1-\epsilon^2}&0\\0&0
    \end{bmatrix}.
    \]
    Then, by \cref{eq:BG_Frechet}, we have
    \begin{equation*}
       \mathbb{D}\mathcal{B}_{(Z,N)}(\Delta Z,\Delta N)=\begin{bmatrix}
                 0&0\\\mathrm{i}\epsilon&0\\\epsilon&0
        \end{bmatrix},\qquad \mathbb{D}\mathcal{G}_{(Z,N)}(\Delta Z,\Delta N)=0.
    \end{equation*}
Therefore,
    \begin{equation*}
        \|\mathbb{L}^{-1}_{(Z,N)}\|\geq\frac{\|(\Delta Z,\Delta N)\|}{\|(\mathbb{D}\mathcal{B}_{(Z,N)}(\Delta Z,\Delta N),\mathbb{D}\mathcal{G}_{(Z,N)}(\Delta Z,\Delta N))\|}=\frac{\sqrt{3-\epsilon^2}}{\sqrt{2}\epsilon}\approx \frac{\sqrt{3}}{\sqrt{2}\epsilon},
    \end{equation*}
    which tends to infinity as $\epsilon\to0$. Hence, the uniform positiveness condition \cref{eq:bound_alpha} is not satisfied, leading to the possible failure of the Rayleigh--Ritz method.
\end{example}

We point out that, although we can construct particular
examples to illustrate the failure of the uniform positiveness condition,
this situation is exceptional and occurs rarely in practice.

\section{Residual analysis}\label{sec:6}


The preceding results and analysis identify conditions under which the Ritz pair $(\tilde{X},N)$ converges.
However, they are a-priori and do not tell us when to stop the Rayleigh--Ritz method.
A natural and widely used stopping criterion is designed in terms of a certain computable residual norm of
an approximate solution. In our context, by \cref{eq:invp2}, the computable residual $\mathcal{T}(\tilde{X},N)$ of
the Ritz pair $(\tilde{X},N)$ is defined as
\begin{equation}\label{eq:residual_T}
    \mathcal{T}(\tilde{X},N)=T_1\tilde{X}f_1(N)+\cdots+T_k\tilde{X}f_k(N).
\end{equation}
Szyld and Xue \cite[Theorem 4.6 and (4.6)]{SzyldXue2014} establish an approximation bound for
a given general approximate invariant pair in terms of its residual norm.
Under the uniform positiveness condition \cref{eq:bound_alpha}, we have proved that
the Ritz pair $(\tilde{X},N)$
converges to $(X,L)$ up to an invertible transformation as $\epsilon \to 0$. Under certain mild conditions,
for a simple $(X,L)$,
Szyld and Xue \cite[Theorem 4.6]{SzyldXue2014} show that the approximation error of a general
(not necessarily Ritz) approximate minimal invariant pair $(\tilde{X},N)$
is bounded by a constant multiple of $\|\mathcal{T}(\tilde{X},N)\|$ when $\|\mathcal{T}(\tilde{X},N)\|$
is sufficiently small.

We are concerned with the size of
$\|\mathcal{T}(\tilde{X},N)\|$ itself. Exploiting \cref{thm:ritzpair_conv_rate}, we next bound
$\|\mathcal{T}(\tilde{X},N)\|$ in terms of $\epsilon$ and show how it converges to zero.

\begin{theorem}\label{thm:residual_bound}
    Under the uniform positiveness condition \cref{eq:bound_alpha},
    assume that $\epsilon<1/\sqrt{1+C_T^2C_N^2\alpha^2}$ is sufficiently small so that the conditions in
    \cref{lem:ritzpairs_perturb} are satisfied, and write
    $C_T:=\max_{1\leq i\leq k}\|T_i\|$ and $C_N:=\sum_{i=1}^k(\|f_i(N)\|+\|\mathbb{D}f_{i(N)}\|)$. Then
    \begin{equation}\label{eq:residual_bound}
        \|\mathcal{T}(\tilde{X},N)\|\leq C_TC_N(1+2\alpha C_TC_N)\epsilon+O(\epsilon^2).
    \end{equation}
\end{theorem}
\begin{proof}
    Since $\mathcal{T}(X,L)=0$, it follows from \cref{eq:residual_T} that
    \begin{equation}\label{eq:residual_bound_1}
        \begin{aligned}
            \|\mathcal{T}(\tilde{X},N)\|&=\|\mathcal{T}(\tilde{X},N)-\mathcal{T}(X,L)\|\\
            &=\left\|\sum_{i=1}^k T_i\left((\tilde{X}-X)f_i(N)+X(f_i(N)-f_i(L))\right)\right\|.
        \end{aligned}
    \end{equation}
    By the analyticity of $f_i$, for $\|L-N\|$ sufficiently small we have
    \begin{equation}\label{eq:residual_bound_2}
        f_i(L)=f_i(N)+\mathbb{D}f_{i(N)}(L-N)+O(\|L-N\|^2).
    \end{equation}
    Combining \cref{eq:ritzpair_conv_rate1,eq:ritzpair_conv_rate2,eq:residual_bound_1,eq:residual_bound_2} and using $\|X\|\leq1$, we obtain
    \begin{align*}
        \|\mathcal{T}(\tilde{X},N)\|&\leq\sum_{i=1}^k\|T_i\|\left(\|\tilde{X}-X\|\|f_i(N)\|+\|X\|\|\mathbb{D}f_{i(N)}\|\|L-N\|\right)+O(\|L-N\|^2)\\
        &\leq C_T(\sum_{i=1}^{k}\|f_i(N)\|+2\alpha C_TC_N^2)\epsilon+O(\epsilon^2)\\
        &\leq C_TC_N(1+2\alpha C_TC_N)\epsilon+O(\epsilon^2).
    \end{align*}
\end{proof}

\section{Numerical experiments}\label{sec:7}

To illustrate the main results and general behavior of the Rayleigh--Ritz method, we present several numerical
experiments. All the computations were run under {\sc Matlab} R2024b with machine precision
$\epsilon_{\rm mach}=2.22\times 10^{-16}$
on an Intel(R) Core(TM) i5-14400 CPU @ 2.5 GHz.

Under the uniform positiveness condition \cref{eq:bound_alpha}, $\tilde{X}$ converges to $X$ up to an
invertible matrix $S$ as $\epsilon\to0$. Since the transformation matrix $S$ may not be explicitly available
unless $\epsilon$ is sufficiently small (cf. \cref{eq:sinV_tildeV}),
$\|\tilde{X}S^{-1}-X\|$ is not suitable for measuring the error of $\tilde X$ and $X$ in the numerical
experiments. A natural choice might be to compare the subspaces $\mathcal{X}$ and $\tilde{\mathcal{X}}$, where
$\tilde{\mathcal{X}}:=\operatorname{span}\{\tilde{X}\}$. However, $\operatorname{rank}(X)$ and
$\operatorname{rank}(\tilde{X})$ may differ unless $\epsilon$ is sufficiently small.
If the dimensions of $\mathcal{X}$ and $\tilde{\mathcal{X}}$ are not equal,
$\sin\angle(\mathcal{X},\tilde{\mathcal{X}})$ is not
symmetric, as we have previously elaborated:
$\min\{\sin\angle(\mathcal{X},\tilde{\mathcal{X}}),\sin\angle(\tilde{\mathcal{X}},\mathcal{X})\}$ may converge
to $0$ even though the Ritz pair does not converge, and
$\max\{\sin\angle(\mathcal{X},\tilde{\mathcal{X}}),\sin\angle(\tilde{\mathcal{X}},\mathcal{X})\}$ may remain
equal to $1$ unless $\epsilon$ is already sufficiently small; $\sin\angle(\mathcal{X},\tilde{\mathcal{X}})=
\sin\angle(\tilde{\mathcal{X}},\mathcal{X})$ is a sine distance of $\tilde{\mathcal{X}}$ and $\mathcal{X}$
with equal dimensions. For unequal dimensional $\tilde{\mathcal{X}}$ and $\mathcal{X}$,
neither their minimum nor maximum provides a proper
measure to assess the convergence or accuracy of the Ritz pair $(\tilde X,N)$.

We notice that
$\mathcal{V}_{\tilde{l}}(\tilde{X}S^{-1},SNS^{-1})=\mathcal{V}_{\tilde{l}}(\tilde{X},N)S^{-1}$
for any invertible matrix $S$, indicating that the subspace
$\mathcal{R}(\mathcal{V}_{\tilde{l}}(\tilde{X},N))$ is invariant under a
transformation matrix $S$. \cref{thm:ritzpair}
has proved that, for
$(\tilde{X},N)$ sufficiently accurate, its minimality index $\tilde{l}$ is equal to the minimality index $l_*$ of
$(X,L)$, so that $\mathcal{V}_{l_*}(X,L)$ and $\mathcal{V}_{l_*}(\tilde{X},N)$ have full column rank.
\cref{thm:ritzpair_conv_rate,thm:sinV_tildeV} indicate that
$\sin\angle(\mathcal{R}(\mathcal{V}_{l_*}(X,L)),\mathcal{R}(\mathcal{V}_{l_*}(\tilde{X},N)))$ and
$\|\tilde XS^{-1}-X\|$ are of $O(\epsilon)$ for a proper $S$.
Therefore, in the numerical experiments, we use
$\sin\angle(\mathcal{R}(\mathcal{V}_{l_*}(X,L)),\mathcal{R}(\mathcal{V}_{l_*}(\tilde{X},N)))$ to assess the
convergence or accuracy of the Ritz pair $(\tilde X,N)$, where we orthonormalized
$\mathcal{V}_{l_*}(X,L)$ and $\mathcal{V}_{l_*}(\tilde{X},N)$.

\subsection{Experiment 1}\label{experiment1}
Consider the NEP $T(\lambda)x=0$ with
\begin{equation}\label{eq:ex1}
    T(\lambda)=\begin{bmatrix}
        T_0(\lambda)&T_1(\lambda)\\0&T_2(\lambda)
    \end{bmatrix},
\end{equation}
where, for $t=\lambda-1$,
\begin{equation*}
    T_0(\lambda)=\begin{bmatrix}
        t^4&0&0\\-2t^3-t^2-t&1&0\\0&0&1
    \end{bmatrix}, T_1(\lambda)=\begin{bmatrix}
    -3t^2+1&2&3\\0&0&0\\0&0&0
    \end{bmatrix},T_2(\lambda)=\begin{bmatrix}
        1&0&0\\0&1&0\\-t^2&0&1
    \end{bmatrix}.
\end{equation*}
$T(\cdot)$ has only one eigenvalue $\lambda_1=1$ in the whole complex plane,
whose algebraic multiplicity is four and geometric multiplicity is
one. We compute its minimal invariant pair
\begin{equation}\label{eq:ex1_XL}
    (X,L)=\left(\begin{bmatrix}
        \frac{\sqrt{2}}{2}&-\frac{\sqrt{10}}{10}&\frac{3\sqrt{35}}{35}&\frac{\sqrt{7}}{7}\\
        0&\frac{\sqrt{10}}{5}&-\frac{\sqrt{35}}{35}&\frac{2\sqrt{7}}{7}\\
        0&0&0&0\\0&0&0&0\\0&0&0&0\\0&0&0&0
        \end{bmatrix},\begin{bmatrix}
            1&\frac{2\sqrt{5}}{5}&-\frac{\sqrt{70}}{10}&-\sqrt{14}\\
            0&1&\frac{5\sqrt{14}}{14}&-\frac{4\sqrt{70}}{35}\\
            0&0&1&\frac{7\sqrt{5}}{5}\\
            0&0&0&1
        \end{bmatrix}\right)
\end{equation}
with $\operatorname{rank}(X)=2$ and the minimality index $l_*=2$, and the corresponding $\mathcal{V}_2(X, L)$ is column orthonormal.

\begin{figure}[htbp]
    \centering
    \makebox[\textwidth][c]{%
        \includegraphics[width=1.08\textwidth,height=0.45\textheight]{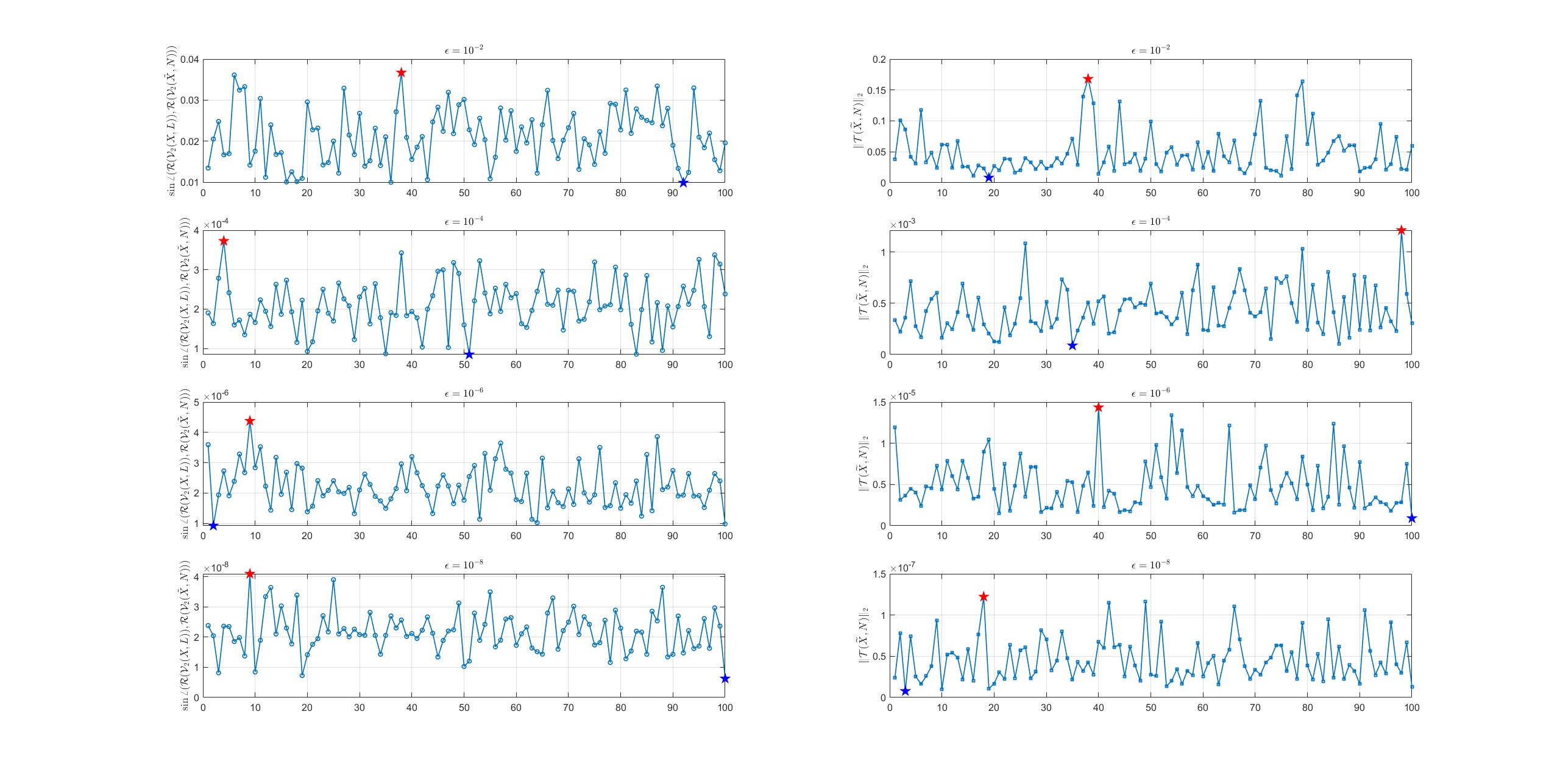}}
    \caption{Curves of $\sin\angle(\mathcal{R}(\mathcal{V}_{2}(X,L)),\mathcal{R}(\mathcal{V}_{2}(\tilde{X},N)))$ and residual norms $\|\mathcal{T}(\tilde{X},N)\|$ for each of the four $\epsilon$ and $100$ random perturbation matrices. The red and blue stars mark the maximum and minimum values, respectively.}
    \label{fig:ex1}
\end{figure}

We took four $\epsilon=10^{-2}, 10^{-4}, 10^{-6}, 10^{-8}$. For each $\epsilon$, we
constructed the $100$ three-dimensional subspaces $\mathcal{W}_\epsilon$ generated by $100$
column orthonormal matrices $W_\epsilon\in \mathbb{R}^{6\times 3}$, which were obtained
by perturbing $W=\begin{bmatrix} I_3;0_{3\times3}\end{bmatrix}$ with random normal
perturbation matrices of standard deviation $\epsilon$ and then
orthonormalizing the columns of the perturbed matrices. Then the
deviations $\sin\angle(\mathcal{X},\mathcal{W}_{\epsilon})$ of $\mathcal{X}$ from $\mathcal{W}_\epsilon$
are $O(\epsilon)$. We used the Rayleigh--Ritz method to compute the $100$ errors
$\max_{i=1,\ldots,4}|\mu_i-\lambda_1|$,
$\sin\angle(\mathcal{R}(\mathcal{V}_{2}(X,L)),\mathcal{R}(\mathcal{V}_{2}(\tilde{X},N)))$ and residual norms
$\|\mathcal{T}(\tilde{X},N)\|$, and recorded their minimum, maximum, and mean values, where
the $\mu_i$ are the four eigenvalues of $N$ that converge to $\lambda_1$.
The results are reported in \cref{tab:ex1}. For each
of the four values of $\epsilon$, \cref{fig:ex1} depicts the $100$ values of $\sin\angle(\mathcal{R}(\mathcal{V}_{2}(X,L)),\mathcal{R}(\mathcal{V}_{2}(\tilde{X},N)))$ and $\|\mathcal{T}(\tilde{X},N)\|$.

\begin{table}[htbp]
\centering
\setlength{\tabcolsep}{9pt}
\renewcommand{\arraystretch}{1.1}
\footnotesize
\caption{The minimum, maximum, and mean of 100 $\max_{i=1,\ldots,4}|\mu_i-\lambda_1|$'s, $\sin\angle(\mathcal{R}(\mathcal{V}_{2}(X,L)),\mathcal{R}(\mathcal{V}_{2}(\tilde{X},N)))$'s and $\|\mathcal{T}(\tilde{X},N)\|$'s.}
\label{tab:ex1}
\begin{tabular}{c|ccc}
\hline
$\epsilon=10^{-2}$ & minimum & maximum & mean \\
\hline
$\max_{i=1,\ldots,4}|\mu_i-\lambda_1|$&$2.248\times10^{-1}$&$6.226\times10^{-1}$&$4.496\times10^{-1}$\\
$\sin\angle(\mathcal{R}(\mathcal{V}_{2}(X,L)),\mathcal{R}(\mathcal{V}_{2}(\tilde{X},N)))$ &$9.891\times10^{-3}$&$3.671\times 10^{-2}$&$2.120\times 10^{-2}$\\
$\|\mathcal{T}(\tilde{X},N)\|$ &$8.143\times10^{-3}$&$1.679\times10^{-1}$&$4.847\times10^{-2}$\\
\hline
$\epsilon=10^{-4}$ & minimum & maximum & mean \\
\hline
$\max_{i=1,\ldots,4}|\mu_i-\lambda_1|$&$6.260\times10^{-2}$&$1.853\times10^{-1}$&$1.283\times10^{-1}$\\
$\sin\angle(\mathcal{R}(\mathcal{V}_{2}(X,L)),\mathcal{R}(\mathcal{V}_{2}(\tilde{X},N)))$ &$8.456\times 10^{-5}$&$3.727\times10^{-4}$&$2.106\times10^{-4}$\\
$\|\mathcal{T}(\tilde{X},N)\|$ &$8.778\times10^{-5}$&$1.214\times10^{-3}$&$4.397\times10^{-4}$\\
\hline
$\epsilon=10^{-6}$ & minimum & maximum & mean \\
\hline
$\max_{i=1,\ldots,4}|\mu_i-\lambda_1|$&$1.157\times10^{-2}$&$5.695\times10^{-2}$&$3.949\times10^{-2}$\\
$\sin\angle(\mathcal{R}(\mathcal{V}_{2}(X,L)),\mathcal{R}(\mathcal{V}_{2}(\tilde{X},N)))$ &$9.246\times10^{-7}$&$4.379\times10^{-6}$&$2.218\times10^{-6}$\\
$\|\mathcal{T}(\tilde{X},N)\|$ &$9.060\times10^{-7}$&$1.435\times10^{-5}$&$4.862\times10^{-6}$\\
\hline
$\epsilon=10^{-8}$ & minimum & maximum & mean \\
\hline
$\max_{i=1,\ldots,4}|\mu_i-\lambda_1|$&$3.067\times10^{-3}$&$1.914\times10^{-2}$&$1.207\times10^{-2}$\\
$\sin\angle(\mathcal{R}(\mathcal{V}_{2}(X,L)),\mathcal{R}(\mathcal{V}_{2}(\tilde{X},N)))$ &$6.254\times10^{-9}$&$4.092\times10^{-8}$&$2.165\times10^{-8}$\\
$\|\mathcal{T}(\tilde{X},N)\|$ &$7.758\times10^{-9}$&$1.222\times10^{-7}$&$4.583\times10^{-8}$\\
\hline
\end{tabular}
\end{table}

As we see from \cref{tab:ex1}, the errors of the four Ritz values are
$O(\epsilon^{1/4})$ for given four $\epsilon$, which are in accordance with
\cref{thm:errorestimate} by noticing that $m_1=4$ as the algebraic and geometric
multiplicities of $\lambda_1 \in \Lambda(L)$
in \cref{eq:ex1_XL} are four and one, respectively.
Meanwhile, \cref{tab:ex1} and \cref{fig:ex1} show that the values of
$\sin\angle(\mathcal{R}(\mathcal{V}_{2}(X,L)),\mathcal{R}(\mathcal{V}_{2}(\tilde{X},N)))$ are $O(\epsilon)$,
indicating that, up to an invertible transformation, $\tilde{X}$
converges to $X$ linearly as $\epsilon\to 0$.

We also recorded the numerical rank of each
$\tilde{X}$ using its truncated SVD with the dropping tolerance $10^{-14}$, the level of $\epsilon_{\rm mach}$,
and observed that
$\operatorname{rank}(\tilde{X})=3$
for every $(\tilde{X},N)$ obtained with $\epsilon=10^{-2},10^{-4},10^{-6}$, but
$\operatorname{rank}(\tilde{X})=2$ for every $(\tilde{X},N)$ obtained with
$\epsilon=10^{-8}$. Since
$\operatorname{rank}(X)=2$, these results indicate that $\sin\angle(\tilde{\mathcal{X}},\mathcal{X})=1$ for
$\epsilon=10^{-2}, 10^{-4},10^{-6}$, which explains why
$\max\{\sin\angle(\mathcal{X},\tilde{\mathcal{X}}),\sin\angle(\tilde{\mathcal{X}},\mathcal{X})\}$ is not a
reasonable measure unless $\epsilon$ is small enough. In the meantime, \cref{tab:ex1} shows that the
residual norms $\|\mathcal{T}(\tilde{X},N)\|$ are $O(\epsilon)$, justifying \cref{thm:residual_bound}.
We also recorded the minimality index $\tilde{l}$ of every Ritz pair $(\tilde{X},N)$, and found
that $\tilde{l}=2=l_*$ for all the $100$ random perturbation matrices and the four values of $\epsilon$.
Therefore, we can use
$\sin\angle(\mathcal{R}(\mathcal{V}_{l_*}(X,L)),\mathcal{R}(\mathcal{V}_{l_*}(\tilde{X},N)))$ to measure
the error of the Ritz pair $(\tilde X,N)$ reliably and robustly, as \cref{tab:ex1} indicates.

All the above confirm that our error bounds and estimates are sharp and cannot be improved.

\subsection{Experiment 2}
Consider the NEP $T(\lambda)x=0$ with
\begin{equation*}
    T(\lambda)=\begin{bmatrix}
        e^{\mathrm{i}\lambda^2}&1\\2&2
    \end{bmatrix}
\end{equation*}
defined in the open rectangle $\Omega=\{\lambda: 2<{\rm Re}(\lambda)<4,\ -1<{\rm Im}(\lambda)<1\}$.
We want to compute the minimal invariant pair
\begin{equation}\label{eq:ex2_XL}
    (X,L)=\left(\frac{1}{\sqrt{4\pi+2}}\begin{bmatrix}
        1&-\sqrt{2\pi}\\-1&\sqrt{2\pi}
    \end{bmatrix},\begin{bmatrix}
        \sqrt{2\pi}&1+\sqrt{2}\pi\\0&2\sqrt{\pi}
    \end{bmatrix}\right)
\end{equation}
of $T(\cdot)$ with ${\rm rank}(X)=1$ and the minimality index $l_*=2$. The
eigenvalues $\lambda_1=\sqrt{2\pi}$, $\lambda_2=2\sqrt{\pi}$ of $L$ and $T(\cdot)$ are simple, and
the corresponding $\mathcal{V}_2(X,L)$ is column orthonormal.

\begin{figure}[htbp]
    \centering
    \makebox[\textwidth][c]{%
        \includegraphics[width=1.08\textwidth,height=0.46\textheight]{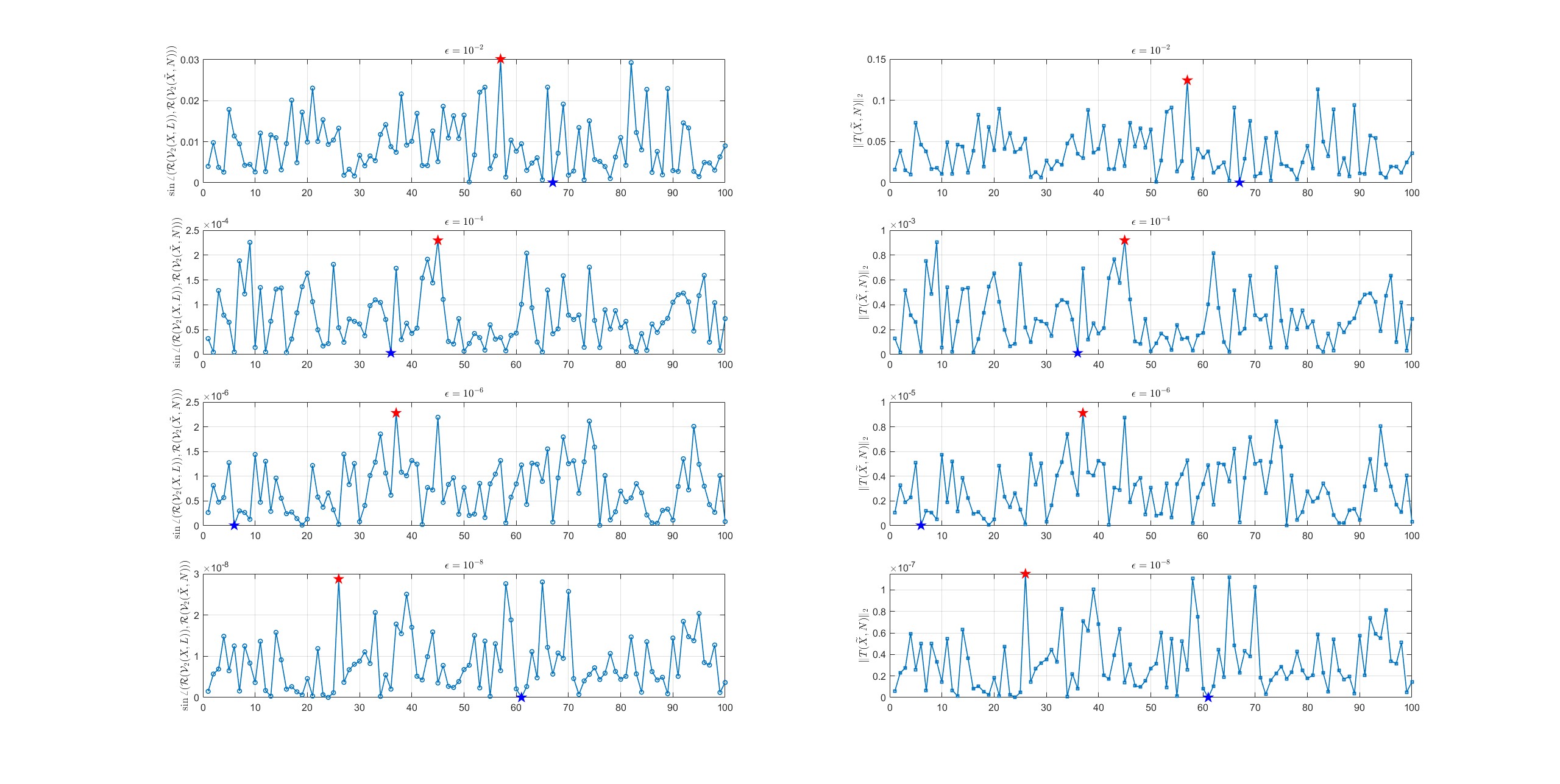}}
    \caption{Curves of $\sin\angle(\mathcal{R}(\mathcal{V}_{2}(X,L)),\mathcal{R}(\mathcal{V}_{2}(\tilde{X},N)))$ and residual norms $\|\mathcal{T}(\tilde{X},N)\|$ for each of the four $\epsilon$ and $100$ random perturbation matrices. The red and blue stars mark the maximum and minimum values, respectively.}
    \label{fig:ex2}
\end{figure}

We took $\epsilon=10^{-2}, 10^{-4}, 10^{-6}, 10^{-8}$. For each $\epsilon$, we generated
$100$ random matrices $W_\epsilon$ to construct
the one-dimensional subspaces $\mathcal{W}_\epsilon$ by perturbing $\begin{bmatrix}
\frac{\sqrt{2}}{2}&-\frac{\sqrt{2}}{2}
\end{bmatrix}^H$ with random normal perturbation matrices of standard deviation $\epsilon$ and then
orthonormalizing the columns of the perturbed matrices. We used the Rayleigh--Ritz method to compute
the $100$ errors $\max_{i=1,2}|\mu_i-\lambda_i|$, $\sin\angle(\mathcal{R}(\mathcal{V}_{2}(X,L)),\mathcal{R}(\mathcal{V}_{2}(\tilde{X},N)))$
and residual norms $\|\mathcal{T}(\tilde{X},N)\|$, and recorded their minimum,
maximum, and mean values. The results are reported in \cref{tab:ex2}. For each of the four values of
$\epsilon$, \cref{fig:ex2} depicts the $100$ values of
$\sin\angle(\mathcal{R}(\mathcal{V}_{2}(X,L)),\mathcal{R}(\mathcal{V}_{2}(\tilde{X},N)))$ and
$\|\mathcal{T}(\tilde{X},N)\|$.

\begin{table}[htbp]
\centering
\setlength{\tabcolsep}{9pt}
\renewcommand{\arraystretch}{1.1}
\footnotesize
\caption{The minimum, maximum, and mean of 100 $\max_{i=1,2}|\mu_i-\lambda_i|$'s, $\sin\angle(\mathcal{R}(\mathcal{V}_{2}(X,L)),\mathcal{R}(\mathcal{V}_{2}(\tilde{X},N)))$'s and $\|\mathcal{T}(\tilde{X},N)\|$'s.}
\label{tab:ex2}
\begin{tabular}{c|ccc}
\hline
$\epsilon=10^{-2}$ & minimum & maximum & mean \\
\hline
$\max_{i=1,2}|\mu_i-\lambda_i|$&$2.327\times10^{-5}$&$1.444\times10^{-2}$&$3.642\times10^{-3}$\\
$\sin\angle(\mathcal{R}(\mathcal{V}_{2}(X,L)),\mathcal{R}(\mathcal{V}_{2}(\tilde{X},N)))$ &$5.835\times10^{-5}$&$3.011\times10^{-2}$&$9.124\times10^{-3}$\\
$\|\mathcal{T}(\tilde{X},N)\|$ &$2.334\times10^{-4}$&$1.242\times10^{-1}$&$3.648\times10^{-2}$\\
\hline
$\epsilon=10^{-4}$ & minimum & maximum & mean \\
\hline
$\max_{i=1,2}|\mu_i-\lambda_i|$&$1.214\times10^{-6}$&$9.117\times10^{-5}$&$2.971\times10^{-5}$\\
$\sin\angle(\mathcal{R}(\mathcal{V}_{2}(X,L)),\mathcal{R}(\mathcal{V}_{2}(\tilde{X},N)))$ &$3.042\times10^{-6}$&$2.297\times10^{-4}$&$7.445\times10^{-5}$\\
$\|\mathcal{T}(\tilde{X},N)\|$ &$1.217\times10^{-5}$&$9.191\times10^{-4}$&$2.978\times10^{-4}$\\
\hline
$\epsilon=10^{-6}$ & minimum & maximum & mean \\
\hline
$\max_{i=1,2}|\mu_i-\lambda_i|$&$2.352\times10^{-9}$&$9.092\times10^{-7}$&$3.000\times10^{-7}$\\
$\sin\angle(\mathcal{R}(\mathcal{V}_{2}(X,L)),\mathcal{R}(\mathcal{V}_{2}(\tilde{X},N)))$ &$5.894\times10^{-9}$&$2.279\times10^{-6}$&$7.520\times10^{-7}$\\
$\|\mathcal{T}(\tilde{X},N)\|$ &$2.358\times10^{-8}$&$9.116\times10^{-6}$&$3.008\times10^{-6}$\\
\hline
$\epsilon=10^{-8}$ & minimum & maximum & mean \\
\hline
$\max_{i=1,2}|\mu_i-\lambda_i|$&$4.806\times10^{-13}$&$1.147\times10^{-8}$&$3.313\times10^{-9}$\\
$\sin\angle(\mathcal{R}(\mathcal{V}_{2}(X,L)),\mathcal{R}(\mathcal{V}_{2}(\tilde{X},N)))$ &$1.205\times10^{-12}$&$2.874\times10^{-8}$&$8.305\times10^{-9}$\\
$\|\mathcal{T}(\tilde{X},N)\|$ &$4.819\times10^{-12}$&$1.150\times10^{-7}$&$3.322\times10^{-8}$\\
\hline
\end{tabular}
\end{table}

As is seen in \cref{tab:ex2}, the errors of the two Ritz values are $O(\epsilon)$,
confirming that the error estimates for Ritz values in \cref{thm:errorestimate} are sharp.
\cref{tab:ex2} and \cref{fig:ex2} show that  $\sin\angle(\mathcal{R}(\mathcal{V}_{2}(X,L)),\mathcal{R}(\mathcal{V}_{2}(\tilde{X},N)))=O(\epsilon)$
for the 100 random perturbation matrices, indicating that, up to an invertible transformation,
the $\tilde{X}$ converged to $X$ linearly as $\epsilon\to 0$.
\cref{tab:ex2} and \cref{fig:ex2} also show that the residual norms $\|\mathcal{T}(\tilde{X},N)\|$ are $O(\epsilon)$, demonstrating \cref{thm:residual_bound}.

We recorded the numerical rank of each
$\tilde{X}$ using its truncated SVD with the dropping tolerance $10^{-14}$,
and observed that $\operatorname{rank}(\tilde{X})=1=\operatorname{rank}(X)$
for the $100$ random perturbation matrices and
the four values of $\epsilon$.
We also recorded the minimality index $\tilde{l}$ of each approximate invariant pair $(\tilde{X},N)$,
and observed that $\tilde{l}=2$ for the $100$ random perturbation matrices and the four values of $\epsilon$,
justifying the reliability and robustness of $\sin\angle(\mathcal{R}(\mathcal{V}_{l_*}(X,L)),\mathcal{R}(\mathcal{V}_{l_*}(\tilde{X},N)))$
as the error measure of the Ritz pair $(\tilde X,N)$.

The numerical results are in accordance with our theoretical results.

\section{Conclusions}\label{sec:8}

We have proposed a general framework of the Rayleigh--Ritz method for computing a desired minimal invariant
pair $(X,L)$ of a regular NEP. Under the hypotheses that the projected NEPs are regular and that the
deviations $\epsilon$ of $\mathcal{X}$ from the projection subspaces $\mathcal{W}_\epsilon$ tend to zero,
we have proved the unconditional convergence of Ritz values, and established
a-priori error estimates for the Ritz values and error bounds for the Ritz pair $(\tilde{X},N)$ and its
residual norm in terms of $\epsilon$.

Our conclusions are that, as $\epsilon\to 0$, there exists a matrix $N$ whose eigenvalues converge
unconditionally to the eigenvalues of $L$, but the convergence of the Ritz
pair $(\tilde{X},N)$ requires the uniform positiveness condition; in case
the uniform positiveness condition is not met or is only poorly satisfied, i.e., $\alpha$
in \eqref{eq:bound_alpha} is very large,
the Rayleigh--Ritz method may fail or work poorly.
These results have nontrivially extended the main results of the Rayleigh--Ritz method
in \cite{JiaStewart2001,JiaZheng2025} for
the linear eigenvalue problem and computing individual simple eigenvalues
and corresponding eigenvectors of the NEP to the Rayleigh--Ritz method
for computing a minimal invariant pair of the NEP.

We have constructed examples to justify the conditional convergence of the Ritz pair $(\tilde X,N)$ and
illustrate how the uniform positiveness condition fails to hold. Specifically, when the uniform
positiveness condition \cref{eq:bound_alpha} fails to hold,
the Ritz pair $(\tilde{X},N)$ is not unique and an improper choice leads to its
non-convergence to the
desired minimal invariant pair $(X,L)$. We have proved that
if $N$ has an eigenvalue that is equal or arbitrarily close to one of
the other eigenvalues of $B(\cdot)$ as $\epsilon\rightarrow 0$, the uniform positiveness condition
must fail to be met. Nevertheless, this situation is exceptional in practice,
and thus the failure of the uniform
positiveness condition is rare. Therefore, the Rayleigh--Ritz method generally converges and works
well for computing a minimal invariant pair of the NEP.
We have presented numerical experiments to demonstrate that
the method indeed performs excellently and the errors of approximate invariant pairs  and their residual
norms achieve $O(\epsilon)$.


\section*{Declarations}
The two authors declare that they have no financial interests, and they read and approved the final manuscript.
\smallskip

{\bf Disclosure on AI Use}.
The authors state that no AI is used in preparing and writing this paper and
assume responsibility for all content.
\smallskip

{\bf Data Availability}. \ Not applicable.

\bibliographystyle{siamplain}
\bibliography{references}

@Article{GuettelTisseur2017,
  title   = {The Nonlinear Eigenvalue Problem},
  author  = {Stefan G{\"u}ttel and Fran{\c{c}}oise Tisseur},
  doi     = {10.1017/S0962492917000034},
  journal = {Acta Numerica},
  volume  = {26},
  year    = {2017},
  pages   = {1--94},
}

@Article{MeerbergenMengiMichielsVanBeeumen2017,
  title   = {Computation of Pseudospectral Abscissa for Large-Scale Nonlinear Eigenvalue Problems},
  author  = {Karl Meerbergen and Emre Mengi and Wim Michiels and Rob Van Beeumen},
  doi     = {10.1093/imanum/drw065},
  journal = {IMA Journal of Numerical Analysis},
  volume  = {37},
  year    = {2017},
  pages   = {1831--1863},
}

@Book{MennickenMoller2003,
  title= {Non-Self-Adjoint Boundary Eigenvalue Problems},
  author= {R. Mennicken and M. M{\"o}ller},
  publisher = {North-Holland},
  address= {Amsterdam},
  series= {North-Holland Mathematics Studies},
  volume= {192},
  year= {2003},
}

@Book{MichielsNiculescu2007,
  title     = {Stability and Stabilization of Time-Delay Systems: An Eigenvalue-Based Approach},
  author    = {Wim Michiels and Silviu-Iulian Niculescu},
  publisher = {SIAM},
  address   = {Philadelphia},
  series    = {Advances in Design and Control},
  volume    = {12},
  year      = {2007},
}

@Book{GuKharitonovChen2003,
  title     = {Stability of Time-Delay Systems},
  author    = {Keqin Gu and Vladimir L. Kharitonov and Jie Chen},
  doi       = {10.1007/978-1-4612-0039-0},
  publisher = {Birkh{\"a}user},
  address   = {Boston, MA},
  series    = {Control Engineering},
  year      = {2003},
}

@Article{KimBennighof2007,
title   = {Fast Frequency Response Analysis of Large-Scale Structures with Non-Proportional Damping},
author  = {Chang-Wan Kim and J. K. Bennighof},
doi     = {10.1002/nme.1796},
journal = {International Journal for Numerical Methods in Engineering},
volume  = {69},
number  = {5},
year    = {2007},
pages   = {978--992},
}

@Article{Voss2003,
author = {Voss, Heinrich},
year = {2003},
month = {01},
pages = {93--105},
title = {A rational spectral problem in fluid-solid vibration},
volume = {16},
journal = {Electronic Transactions on Numerical Analysis}
}

@Article{MehrmannVoss2004,
author = {Mehrmann, Volker and Voss, Heinrich},
title = {Nonlinear eigenvalue problems: a challenge for modern eigenvalue methods},
journal = {GAMM-Mitteilungen},
volume = {27},
number = {2},
pages = {121--152},
doi = {10.1002/gamm.201490007},
year = {2004}
}

@Article{NLEVP2013,
author = {Betcke, Timo and Higham, Nicholas J. and Mehrmann, Volker and Schr\"{o}der, Christian and Tisseur, Fran\c{c}oise},
title = {{NLEVP}: A Collection of Nonlinear Eigenvalue Problems},
journal = {ACM Transactions on Mathematical Software},
year = {2013},
issue_date = {February 2013},
publisher = {Association for Computing Machinery},
address = {New York, NY, USA},
volume = {39},
number = {2},
doi = {10.1145/2427023.2427024},
}

@Book{Lancaster1966,
  title     = {Lambda-Matrices and Vibrating Systems},
  author    = {Peter Lancaster},
  doi       = {10.1016/C2013-0-01959-7},
  publisher = {Pergamon},
  year      = {1966},
  isbn      = {978-0-08-011664-8},
}

@Article{AnseloneRall1968,
  author  = {Anselone, P. M. and Rall, L. B.},
  title   = {The solution of characteristic value-vector problems by {Newton's} method},
  journal = {Numerische Mathematik},
  volume  = {11},
  pages   = {38--45},
  year    = {1968},
  doi     = {10.1007/BF02165469},
}

@Article{Neumaier1985,
  author  = {Neumaier, A.},
  title   = {Residual Inverse Iteration for the Nonlinear Eigenvalue Problem},
  journal = {SIAM Journal on Numerical Analysis},
  volume  = {22},
  number  = {5},
  pages = {914--923},
  year = {1985},
  doi = {10.1137/0722055},
}

@PhdThesis{Schreiber2008,
  title  = {Nonlinear Eigenvalue Problems: Newton-Type Methods and Nonlinear Rayleigh Functionals},
  author = {Karl Schreiber},
  school = {Technische Universit{\"a}t Berlin},
  year   = {2008},
  url    = {http://www.math.tu-berlin.de/~schreibe/},
}

@Article{Li1992,
author = {Li, R. C.},
title = {Compute multiply nonlinear eigenvalues},
publisher = {Journal of Computational Mathematics},
year = {1992},
journal = {Journal of Computational Mathematics},
volume = {10},
number = {1},
pages = {1--20},
doi={10.4208/jcm.v10.n1.p1}
}

@Article{Kressner2009,
  author  = {Daniel Kressner},
  title   = {A block {Newton} method for nonlinear eigenvalue problems},
  journal = {Numerische Mathematik},
  volume  = {114},
  pages   = {355--372},
  year    = {2009},
  doi     = {10.1007/s00211-009-0259-x},
}

@Article{Beyn2012,
title = {An integral method for solving nonlinear eigenvalue problems},
journal = {Linear Algebra and its Applications},
volume = {436},
number = {10},
pages = {3839-3863},
year = {2012},
doi = {10.1016/j.laa.2011.03.030},
author = {Wolf-Jürgen Beyn},
}

@Article{Werner1971,
title   = {Das {Spektrum} von Operatorscharen mit verallgemeinerten {Rayleigh Quotienten}},
author  = {Bodo Werner},
doi     = {10.1007/BF00250487},
journal = {Archive for Rational Mechanics and Analysis},
volume  = {42},
year    = {1971},
pages   = {223--238},
}

@Article{Voss2004,
  author  = {Voss, H.},
  title   = {An {Arnoldi} Method for Nonlinear Eigenvalue Problems},
  journal = {BIT Numerical Mathematics},
  volume  = {44},
  pages   = {387--401},
  year    = {2004},
  doi     = {10.1023/B:BITN.0000039424.56697.8b},
}

@Article{BetckeVoss2004,
author = {Timo Betcke and Heinrich Voss},
title = {A {Jacobi--Davidson}-type projection method for nonlinear eigenvalue problems},
journal = {Future Generation Computer Systems},
volume = {20},
number = {3},
pages = {363--372},
year = {2004},
doi = {10.1016/j.future.2003.07.003},
}

@Article{Voss2007,
  title   = {A {Jacobi--Davidson} Method for Nonlinear and Nonsymmetric Eigenproblems},
  author  = {Heinrich Voss},
  doi     = {10.1016/j.compstruc.2006.08.088},
  journal = {Computers \& Structures},
  volume  = {85},
  number  = {17},
  year    = {2007},
  pages   = {1284--1292},
}

@Article{LiaoBaiLeeKo2010,
  title   = {Nonlinear {Rayleigh--Ritz} Iterative Method for Solving Large Scale Nonlinear Eigenvalue Problems},
  author  = {Ben-Shan Liao and Zhaojun Bai and Lie-Quan Lee and Kwok Ko},
  doi     = {10.11650/twjm/1500405872},
  journal = {Taiwanese Journal of Mathematics},
  volume  = {14},
  number  = {3A},
  year    = {2010},
  pages   = {869--883},
}

@Article{Effenberger2013,
author = {Effenberger, C.},
title = {Robust Successive Computation of Eigenpairs for Nonlinear Eigenvalue Problems},
journal = {SIAM Journal on Matrix Analysis and Applications},
volume = {34},
number = {3},
pages = {1231--1256},
year = {2013},
doi = {10.1137/120885644},
}

@Article{GuoLinWang1995,
  title = {Nonequivalence deflation for the solution of matrix latent value problems},
  author = {Jong-Shenq Guo and Wen-Wei Lin and Chern-Shuh Wang},
  journal = {Linear Algebra and its Applications},
  volume = {231},
  pages = {15--45},
  year = {1995},
  doi = {10.1016/0024-3795(95)90004-7},
}

@Article{Meerbergen2001,
author = {Meerbergen, Karl},
title = {Locking and Restarting Quadratic Eigenvalue Solvers},
journal = {SIAM Journal on Scientific Computing},
volume = {22},
number = {5},
pages = {1814--1839},
year = {2001},
doi = {10.1137/S106482759935174X},
}

@Article{shao2026,
  title     = {Stabilizing the {R}ayleigh-–{R}itz procedure by randomization},
  author    = {Shao, Nian},
  journal   = {arXiv preprint},
  year      = {2026},
  doi={ 2508.20456v3}
}

@Article{YokotaSakurai2013,
  title={A projection method for nonlinear eigenvalue problems using contour integrals},
  author={Shinnosuke Yokota and Tetsuya Sakurai},
  journal={JSIAM Letters},
  volume={5},
  number={},
  pages={41--44},
  year={2013},
  doi={10.14495/jsiaml.5.41}
}

@Article{HuangLinMehrmann2016,
author = {Huang, Tsung-Ming and Lin, Wen-Wei and Mehrmann, Volker},
title = {A {Newton}-Type Method with Nonequivalence Deflation for Nonlinear Eigenvalue Problems Arising in Photonic Crystal Modeling},
journal = {SIAM Journal on Scientific Computing},
volume = {38},
number = {2},
pages = {B191-B218},
year = {2016},
doi = {10.1137/151004823},
}

@Article{BetckeMartaVoss2017,
author = {Betcke, Marta M. and Voss, Heinrich},
title = {Restarting iterative projection methods for {Hermitian} nonlinear eigenvalue problems with minmax property},
journal = {Numerische Mathematik},
volume = {135},
number = {2},
pages = {397--430},
year = {2017},
doi = {10.1007/s00211-016-0804-3},
}

@Article{Jarlebring2019,
author = {Jarlebring, Elias},
title = {Broyden's Method for Nonlinear Eigenproblems},
journal = {SIAM Journal on Scientific Computing},
volume = {41},
number = {2},
pages = {A989-A1012},
year = {2019},
doi = {10.1137/18M1173150},
}

@Article{JiaZheng2025,
  title   = {An Analysis of the {Rayleigh--Ritz} and Refined {Rayleigh--Ritz} Methods for Regular Nonlinear Eigenvalue Problems},
  author  = {Zhongxiao Jia and Qingqing Zheng},
  doi     = {10.1137/23M161392X},
  journal = {SIAM Journal on Matrix Analysis and Applications},
  number  = {1},
  volume  = {46},
  year    = {2025},
  month   = mar,
  pages   = {676--701},
}

@Article{JiaStewart2001,
  title   = {An Analysis of the {Rayleigh--Ritz} Method for Approximating Eigenspaces},
  author  = {Zhongxiao Jia and G. W. Stewart},
  doi     = {10.1090/S0025-5718-00-01208-4},
  journal = {Mathematics of Computation},
  volume  = {70},
  year    = {2001},
  pages   = {637--647},
}

@book{Stewart2001,
  author    = {G. W. Stewart},
  title     = {Matrix Algorithms, Vol. II: Eigensystems},
  publisher = {SIAM},
  address   = {Philadelphia},
  year      = {2001},
  doi       = {10.1137/1.9780898718058}
}

@TechReport{BetckeKressner2009,
  author      = {Timo Betcke and Daniel Kressner},
  title       = {Perturbation, Computation and Refinement of Invariant Pairs for Matrix Polynomials},
  institution = {Seminar for Applied Mathematics, ETH Zurich},
  number      = {2009-21},
  year        = {2009},
  month       = jul,
}

@Article{SzyldXue2014,
  author={Szyld, Daniel B. and Xue, Fei},
  journal={IMA Journal of Numerical Analysis}, 
  title={Several properties of invariant pairs of nonlinear algebraic eigenvalue problems}, 
  year={2014},
  volume={34},
  number={3},
  pages={921--954},
  doi={10.1093/imanum/drt026}
}

@Article{GraggTapia1974,
  title   = {Optimal Error Bounds for the {Newton--Kantorovich} Theorem},
  author  = {W. B. Gragg and R. A. Tapia},
  journal = {SIAM Journal on Numerical Analysis},
  volume  = {11},
  year    = {1974},
  pages   = {10--13},
  doi={10.1137/0711002}
}

@Article{Ortega1968,
  title   = {The {Newton--Kantorovich} Theorem},
  author  = {J. M. Ortega},
  journal = {The American Mathematical Monthly},
  volume  = {75},
  year    = {1968},
  pages   = {658--660},
}

@book{Ahlfors1979,
  author    = {Ahlfors, Lars V.},
  title     = {Complex Analysis: An Introduction to the Theory of Analytic Functions of One Complex Variable},
  edition   = {3},
  publisher = {McGraw--Hill},
  year      = {1979}
}
\end{document}